\documentclass[a4paper,12pt]{article}
\usepackage{amsfonts,amsthm,amsmath,amsfonts,latexsym,amssymb}
\usepackage[utf8]{inputenc}
\usepackage{graphicx,upref,calligra}
\usepackage[svgnames]{xcolor}
\usepackage{mathrsfs}
\usepackage[colorlinks=true,linkcolor=RoyalBlue,citecolor=azul]{hyperref}
\usepackage{bbm}
\usepackage{enumitem}
\usepackage{authblk}

\makeatletter
\renewcommand{\@fnsymbol}[1]{%
  \ifcase#1\or *\or **\or ***\else\@ctrerr\fi}
\makeatother

\newtheorem{fed}{Definition}[section]
\newtheorem{teo}[fed]{Theorem}
\newtheorem*{teo*}{Theorem}
\newtheorem{lem}[fed]{Lemma}
\newtheorem{cor}[fed]{Corollary}
\newtheorem{pro}[fed]{Proposition}
\theoremstyle{definition}
\newtheorem{rem}[fed]{Remark}

\numberwithin{equation}{section}

\definecolor{titleblue}{rgb}{0.13,0.49,0.69}
\definecolor{mylred}{rgb}{0.85,0.24,0.2}
\definecolor{myblue}{rgb}{0,0.33,0.55}
\definecolor{myyellow}{rgb}{0.42,0.24,0.52}
\definecolor{mygreen}{rgb}{0.12,0.5,0.29}
\definecolor{myred}{rgb}{0.74,0.13,0.13}
\definecolor{mylblue}{rgb}{0.2,0.75,1}
\definecolor{mylgreen}{rgb}{0.68,0.98,0.6}
\definecolor{mylyellow}{rgb}{0.86,0.85,0.55}
\definecolor{myllyellow}{rgb}{0.87,0.86,0.56}
\definecolor{naranja}{RGB}{249,153,96}
\definecolor{sidebardarkcolor}{rgb}{0.21,0.31,0.40}
\definecolor{sidebarlightcolor}{rgb}{0.7,0.77,0.836}
\definecolor{azul}{rgb}{0.1,0.6,0.86}

\def\EOE{\hfill $\blacktriangle$}

\def\bdem{\begin{proof}}
\def\edem{\end{proof}}
\def\ds{\displaystyle}

\def\bm{\left(\begin{array}}
\def\em{\end{array}\right)}
\def\ben{\begin{enumerate}}
\def\een{\end{enumerate}}
\def\barr{\begin{array}}
\def\earr{\end{array}}

\def\eps{\varepsilon}
\def\fii{\varphi }

\def\w{\omega}

\def\Z{\mathbb{Z}}
\def\R{\mathbb{R}}
\def\C{\mathbb{C}}

\def\ddd{\mathscr{D}}

\def\cS{{\cal S}}

\newcommand{\peso}[1]{ \quad \text{ \rm  #1 } \quad }

\DeclareMathOperator{\Preal}{Re} \DeclareMathOperator{\Pim}{Im}
\DeclareMathOperator{\Tr}{T}

\DeclareMathOperator{\supp}{supp}

\DeclareMathOperator{\sgn}{sgn}

 \DeclareFontFamily{U}{wncy}{}
    \DeclareFontShape{U}{wncy}{m}{n}{<->wncyr10}{}
    \DeclareSymbolFont{mcy}{U}{wncy}{m}{n}
    \DeclareMathSymbol{\Sh}{\mathord}{mcy}{"58}

\newcommand{\pint}[1]{\displaystyle \left \langle\, #1 \, \right\rangle}

\newcommand{\conv}{\xrightarrow[n\rightarrow\infty]{}}

\newcommand{\cicom}{C^\infty_c(\R)}

\newcommand{\eledos}{L^2(\R)}

\newcommand{\eleuno}{L^1(\R)}

\newcommand{\czo}[2]{\mbox{\small{CZO}}(#1,#2)}

\newcommand{\sw}{\mathcal{S}(\R)}

\newcommand{\ip}[2]{\langle #1,\, #2\rangle}

\DeclareMathOperator{\vspan}{span}
\DeclareMathOperator{\lev}{lev}

\begin{document}
\title{Unconditional Daubechies wavelet bases and Boyd indices}

\author[1]{Elona Agora\thanks{%
\texttt{elona.agora@cunef.edu}.
Partially supported by Grant PID2022-142202NB-I00.}}

\author[2]{Jorge Antezana\thanks{%
\texttt{jorge.antezana@ub.edu}.
Partially supported by Grant PID2024-160033NB-I00.}}

\affil[1]{Department of Mathematics\protect\\
CUNEF Universidad, Madrid, Spain}

\affil[2]{Department of Mathematics and Computer Science\protect\\
Universitat de Barcelona, Barcelona, Spain}

\date{}

\maketitle
\vspace{-1em}

\begin{abstract}
\hyphenpenalty=5000
\exhyphenpenalty=5000
\noindent
We characterize unconditionality of compactly supported Daubechies wavelet bases in reflexive rearrangement-invariant Banach function spaces on $\mathbb R$. More precisely, if $X$ is such a space and $\psi$ is a compactly supported Daubechies wavelet of class $C^1$, then the associated wavelet system is an unconditional basis of $X$ if and only if
$$
0<\beta_X \quad{ \text{and} } \quad \alpha_X<1.
$$
Thus, unconditionality is not only a consequence of favorable analytic and geometric properties of the space, but it also detects them. Moreover, this establishes, for compactly supported Daubechies wavelets on $\mathbb R$, the converse to a result of Soardi, who proved that non-trivial Boyd indices imply unconditionality of sufficiently regular wavelet bases in rearrangement-invariant spaces. 
The proof passes through Boyd's theorem, with the Hilbert transform providing the link between wavelet unconditionality and the dilation geometry of the space. The way we make the Hilbert transform appear is through  an average of operators constructed with the wavelet. These operators and the averaging procedure are inspired by the dyadic averaging methods of Petermichl and Hytönen. We also prove norm convergence of the corresponding averaged truncated operators in both weighted and rearrangement-invariant settings.

\end{abstract}

\medskip


\medskip


\medskip

\tableofcontents


\section{Introduction}

One of the basic questions in wavelet analysis is not only whether a function can
be expanded in a wavelet basis, but what the stability of such an expansion says
about the ambient space.  In a Banach function space, unconditionality of a wavelet
basis means that the norm of the space is compatible with the cancellations,
localization, and scale structure encoded by the basis.  It is therefore natural to
ask whether unconditionality is merely a consequence of good analytic and geometric properties of the space, or whether it can also detect them. 

\medskip

The model case is the weighted Lebesgue scale.  A theorem of Lemari\'e--Rieusset
\cite{Le} states that, for smooth Daubechies multiresolution analyses with
compactly supported wavelets and \(1<p<\infty\), the following conditions on a
positive Borel measure \(\mu\) are equivalent: the multiresolution projections
\(P_j\) are bounded on \(L^p(d\mu)\) with the expected convergence properties;
\(d\mu=v(x)\,dx\) with \(v\in A_p\); and the associated wavelets form an
unconditional basis of \(L^p(d\mu)\).  Thus, in the weighted \(L^p\) setting,
wavelet unconditionality does not simply follow from the Muckenhoupt condition: it
characterizes it.

\medskip

The purpose of the present paper is to complete this picture  in the setting of reflexive rearrangement-invariant spaces. For a rearrangement-invariant
Banach function space \(X\) on \(\mathbb R\), the structural condition playing the corresponding role of the Muckenhoupt condition
is the non-triviality of the Boyd indices,
$$
0<\beta_X\quad \mbox{and}\quad \alpha_X<1.
$$
These indices describe the behavior of dilations on \(X\). By Boyd's
theorem, their non-triviality is equivalent to the boundedness of the
Hilbert transform on \(X\).
In 1997, Soardi~\cite{So} proved that non-trivial Boyd indices imply
unconditionality of sufficiently regular wavelet bases in
rearrangement-invariant spaces. Thus,
$$
0<\beta_X\leq\alpha_X<1
\quad\Longrightarrow\quad
\text{wavelet unconditionality in }X.
$$
The aim of the present paper is to prove the converse for compactly supported Daubechies wavelets. To the best of our knowledge, this problem has remained open since Soardi's work.
We prove that, for a compactly supported Daubechies mother wavelet of class \(C^1\), unconditionality of the associated wavelet system is  equivalent to the
non-triviality of the Boyd indices, and hence to the boundedness of the Hilbert transform. The role of the Hilbert transform in our proof is not merely formal: it serves as a bridge connecting wavelet unconditionality with the dilation geometry of the ambient space.
Our main theorem is the following.

\medskip

\begin{teo}[Main theorem]\label{intro:main-theorem}
Let \(X\) be a reflexive rearrangement-invariant Banach function space on
\(\mathbb R\), and let \(\psi\) be a compactly supported Daubechies mother
wavelet of class \(C^1\).  Then the following assertions are equivalent:
\begin{enumerate}[label=\textup{(\roman*)}]
\item The Boyd indices of \(X\) are non-trivial:
\[
0<\beta_X\le \alpha_X<1 .
\]
\item The Daubechies wavelet system \(\{\psi_J:J\in\mathcal D\}\) is an
unconditional basis of \(X\).
\item The Hilbert transform is bounded on \(X\).
\end{enumerate}
\end{teo}

The equivalence between \textup{(i)} and \textup{(iii)} is Boyd's theorem, while \textup{(i)}\(\Rightarrow\)\textup{(ii)} follows from Calderón--Zygmund theory and, in this setting, also from Soardi's interpolation argument.  Hence the new content of the theorem is the implication $ \mathbf{\textup{(ii)}\Longrightarrow\textup{(iii)}}$. To prove this implication the idea is, roughly speaking, to construct operators whose norms are uniformly bounded as a consequence of the unconditionality, and to write the Hilbert transform as an average of these operators. The definition of these operators is inspired by Petermichl's dyadic shifts~\cite{Pchl}, usually denoted by the Cyrillic letter $\Sh$ (sha), for this reason, we call them smooth sha operators.  For 

$$ \beta=(\beta_j)_{j\in\mathbb Z}\in\{0,1\}^{\mathbb Z}, $$

let \(\mathcal D^\beta\) denote the corresponding generalized system, and for $r\in [1, 2]$, let \(r\mathcal D^\beta\) denote its dilation.  These systems provide the translation and scale parameters needed in the average procedure (see Subsection~\ref{gds} for more details). They  are standard in dyadic harmonic analysis and were introduced by Nazarov, Treil and Volberg in~\cite{NTV}.
Fix two real-valued compactly supported functions \(f,g\in L^2(\mathbb R)\), define $\widetilde g(x):=g(-x)$, and assume that the pair \((f,\widetilde g)\) satisfies the admissibility condition (see Subsection~\ref{admissibility}). If \(J=[a,a+\lambda)\) is an interval, we write

$$ f_J(x):=\lambda^{-1/2}f\left(\frac{x-a}{\lambda}\right), \qquad g_J(x):=\lambda^{-1/2}g\left(\frac{x-a}{\lambda}\right). $$

For a family \(r\mathcal D^\beta\), we define the smooth sha operator by

$$ \Sh_{m,n}^{f,g,r,\beta}\phi = \sum_{j=-m}^{n} \sum_{J\in r\mathcal D_j^\beta} \langle \phi,g_J\rangle\,f_J . $$

When no confusion can arise, we will simply call it ``sha operator''. Following the averaging ideas of Petermichl~\cite{Pchl,Pchl07} and Hytönen~\cite{Hy}, we obtain the exact identity

\[
\int_1^2
\int_{\{0,1\}^{\mathbb Z}}
\Sh_{m,n}^{f,g,r,\beta}\phi\,
d\mu(\beta)\,\frac{dr}{r}
=
\int_{2^{-m}}^{2^{n+1}}
f_t*\widetilde g_t*\phi\,\frac{dt}{t},
\]
valid for every \(m,n\ge1\), where \(\mu\) is the product Bernoulli measure on \(\{0,1\}^{\mathbb Z}\).
As \(m,n\to\infty\), the continuous Calder\'on integral on the
right-hand side converges uniformly in \(x\), for every
\(\phi\in\mathcal S(\mathbb R)\), and therefore so do the averaged
discrete operators. Its limit is
\[
A I_{\mathrm d}\phi+B H\phi,
\]
where
\[
A=
\lim_{R\to\infty}
\int_{-R}^{R}
\frac1y\int_0^y(f*\widetilde g)(z)\,dz\,dy,
\qquad
B=
\pi\int_0^\infty(f*\widetilde g)(z)\,dz.
\]
Thus averaging converts the discrete sha operators into a translation and dilation invariant operator of the form \(AI_{\mathrm d}+BH\). The remaining issue is to show that, in the Daubechies setting, the Hilbert-transform component does not vanish. It should be mentioned that the combinatorial arguments used in the case of the Haar wavelet are not available in this setting. We apply this formula with  $g=\psi$ and a suitable  dyadic descendant \(\Xi\) of \(\psi\) for which 
\[
B=B(\Xi,\psi)=\pi \int_0^\infty(\Xi* \widetilde \psi)(x)\,dx\neq0.
\]
The existence of $\Xi$ is the crucial non-degeneracy property which ensures that the Hilbert-transform component survives the averaging procedure. The  implication $\mathbf{\textup{(ii)}\Longrightarrow\textup{(iii)}}$ can be summarized as follows. 
Unconditionality provides uniform bounds for the smooth sha operators associated with \(\psi\) and \(\Xi\), and these bounds are preserved under averaging. Since the averaged limit is \(AI_{\mathrm d}+BH\) with \(B\neq0\), it follows that the Hilbert transform is bounded on \(X\). Boyd's theorem then yields the non-triviality of the Boyd indices.

\medskip

We also establish norm convergence of the averaged representation. More precisely, we obtain the following result for finite linear combinations of dyadic descendants of \(\psi\).

\medskip

\begin{teo}[Norm convergence]
\label{intro:norm-convergence}
Let \(\psi\) be a compactly supported Daubechies wavelet of class \(C^N\), normalized such that \(\operatorname{supp}\psi=[0,M]\) and $M=2N-1$. Let \(X\) be either a weighted
space \(L^p(u)\), \(1<p<\infty\), \(u\in A_p\), or a reflexive
rearrangement-invariant Banach function space with
\[
0<\beta_X\leq\alpha_X<1.
\]
Fix \(j\geq1\), and let
\[
\Xi
=
\sum_{k=-(M-1)}^{M2^j-1}
a_k\,2^j\psi(2^j\cdot-k),
\qquad a_k\in\mathbb R.
\]
Then, for every \(f\in X\),
\[
\int_1^2
\int_{\{0,1\}^{\mathbb Z}}
\Sh_{m,n}^{\Xi,r,\beta}f\,
d\mu(\beta)\,\frac{dr}{r}
\longrightarrow
(AI_{\mathrm d}+BH)f
\qquad\text{in }X,
\]
as \(m,n\to\infty\), where \(A\) and \(B\) are the constants
associated with the pair \((\Xi,\psi)\) in the averaged representation formula.
\end{teo}

\subsection*{Relation to previous work}

The relation between unconditional bases and the geometry of rearrangement-invariant spaces has a classical precedent in the Haar setting. In the finite-measure setting, classical results, summarized in Lindenstrauss and Tzafriri \cite[Theorem~2.c.6]{LTII}, show that, for a separable rearrangement-invariant Banach function space \(X\) on \([0,1]\), the Haar system is an unconditional basis of \(X\) if and only if the Boyd indices are non-trivial; moreover, this is equivalent to the existence of an unconditional basis in \(X\) in this finite-measure context.

\medskip

In the infinite-measure setting, Soardi \cite{So} established the sufficient direction: non-trivial Boyd indices imply unconditionality of sufficiently regular wavelet bases in rearrangement-invariant spaces on $\R$.
In particular, our main theorem proves the converse for smooth compactly supported Daubechies wavelets.

\medskip

A second line of related work concerns representations of singular integral operators by averages of dyadic or wavelet operators. Our averaging procedure is closely related to Petermichl's dyadic-shift representation of the Hilbert transform \cite{Pchl,Pchl07} and to Hytönen's refinement of this representation \cite{Hy}. Smooth-wavelet analogues of dyadic representation theorems were later developed by Hytönen and Lappas \cite{HyLa}. A different, more continuous approach was introduced by Di Plinio, Wick and Williams \cite{DWW}, who represent Calderón--Zygmund operators in terms of averages of continuous wavelet projections. The direction of our argument is different. Rather than starting from a prescribed Calderón--Zygmund operator and representing it in terms of dyadic or wavelet operators, we start from a smooth wavelet that generates an unconditional basis, we construct the smooth sha operators, which turn out to be uniformly bounded, and then after an averaging procedure we obtain an operator of the form
$$ A I_{\mathrm d}+BH, $$
with \(A\) and \(B\) explicitly determined by the pair of functions used in the construction of the sha operators. Note that any operator that is invariant by translations and dilations has this form, and we want to preserve both invariants in the limit. 

\subsection*{Organization of the paper} 

 Section~\ref{preliminares} contains the preliminaries: generalized dyadic systems, the normalization of
Daubechies wavelets, rearrangement-invariant spaces, Boyd indices, and the Hilbert
transform.  Section~\ref{C type formula} proves the continuous Calder\'on formula
and the averaged discrete representation over generalized dyadic systems, including
the explicit constants \(A\) and \(B\).  Section~\ref{incon} develops the square-function estimates, while
Subsection~\ref{sec:main-technical-result} proves the non-degeneracy theorem
for Daubechies descendants. Section~\ref{proof of TL} establishes the uniform boundedness of the sha operators
with descendant outputs in the natural support range and thereby completes the proof
of the main equivalence theorem. Finally, Section~\ref{convergencia} establishes
the norm convergence of the averaged truncated sha operators.

\section{Preliminaries}\label{preliminares}

\subsection{Generalized dyadic systems} \label{gds}

Recall that the standard dyadic family is
\begin{equation}\label{def Dj}
\ddd=\bigcup_{j\in\Z}\ddd_j \peso{where} \ddd_j=\big\{\big[2^{j} k,2^{j} (k+1)\big):\ j,k\in\Z\big\}.
\end{equation}

We will also use the generalized dyadic lattices, introduced by Nazarov, Treil and Volberg in Section~9.1 of \cite{NTV}.  
Given $\beta=\{\beta_n\}_{n\in\Z}$, where each $\beta_n\in\{0,1\}$, define the numbers 
\begin{equation}\label{betax}
x_j=\sum_{k<j} 2^{k}\beta_k.
\end{equation}

The generalized dyadic family associated with $\beta$ is 
$$
\ddd^\beta:=\bigcup_{j\in\Z}\ddd_j^\beta \peso{where} \ddd_j^\beta:=\ddd_j+x_j.
$$
Thus $\{0,1\}^\Z$ gives a natural parametrization of these translated dyadic systems. 
For $J\in r\ddd_i^\beta$ we have $|J|=r2^{i}$; we call $i$ the level of $J$ and write $\lev(J)=i$.

\begin{rem}\label{simple translation}
Let $\beta\in\{0,1\}^\Z$. Since $\ddd_j+x=\ddd_j+y$ whenever $x\equiv y \mod 2^j$, if we fix $j_0\in\Z$, then for every $j\leq j_0$ it holds that
$$
\ddd^\beta_j = \ddd_j+x_{j_0}.
$$
\EOE
\end{rem}

We will also consider the scaled dyadic systems
$$
r\ddd^\beta_j=\{rJ:\ J\in\ddd^\beta_j\}
$$ 
and, for fixed $r$, $r\ddd^\beta$ denotes the union of the sets $r\ddd^\beta_j$.  It is enough to take the dilation parameter $r$ in $[1,2]$, since a dyadic change of scale is already encoded by the level index. 

\subsection{Compactly supported wavelets and Daubechies wavelets}
\label{subsec:wavelet-preliminaries}

In this subsection we will recall some facts about wavelets, with  particular emphasis on compactly supported Daubechies wavelets. We refer  to \cite{Dau,HW,Mallat,W1} for more 
details and proofs of the standard facts. 
We first fix the normalization used throughout the paper.  If
\(J=[a,a+\lambda)\) is an interval, with \(\lambda=|J|\), and if
\(u\in L^2(\R)\), we set
\begin{equation}\label{eq:uJ-definition}
u_J(x):=\lambda^{-1/2}u\left(\frac{x-a}{\lambda}\right).
\end{equation}
For the standard dyadic interval
\[
J_{j,k}:=[2^j k,2^j(k+1)),\qquad j,k\in\Z,
\]
this gives
\begin{equation}\label{eq:wavelet-jk-current-convention}
u_{j,k}(x):=u_{J_{j,k}}(x)
=2^{-j/2}u(2^{-j}x-k).
\end{equation}
This convention is adapted to the dyadic system \(\ddd\) introduced in
\eqref{def Dj}: intervals in \(\ddd_j\) have length \(2^j\). Thus larger
values of \(j\) correspond to large scales.  It is the inverse of the more
common wavelet convention
\[
u^{\rm st}_{m,k}(x):=2^{m/2}u(2^m x-k),
\]
and the two are related by the change of index \(m=-j\). 
\begin{fed}
A function \(\psi\in L^2(\R)\) is an orthonormal mother wavelet if
\[
\{\psi_{j,k}:j,k\in\Z\}
\]
is an orthonormal basis of \(L^2(\R)\), with \(\psi_{j,k}\) defined by
\eqref{eq:wavelet-jk-current-convention}.  Equivalently,
\(\{\psi_J:J\in\ddd\}\) is an orthonormal basis of \(L^2(\R)\).
\end{fed}

We use the corresponding multiresolution notation in the same scale
convention.  Let \(\varphi\) be a scaling function and define
\[
\varphi_{j,k}(x):=2^{-j/2}\varphi(2^{-j}x-k),
\qquad
V_j:=\overline{\vspan}\{\varphi_{j,k}:k\in\Z\}.
\]
Then the nesting is\footnote{Note that it goes in the reverse direction because of our convention.}
\begin{equation}\label{eq:MRA-nesting-current}
V_{j+1}\subset V_j,\qquad j\in\Z,
\end{equation}
and the detail space at scale \(j\) is
\[
W_j:=V_j\ominus V_{j+1}.
\]
For each \(j\), the family \(\{\varphi_{j,k}:k\in\Z\}\) is an orthonormal
basis of \(V_j\), while \(\{\psi_{j,k}:k\in\Z\}\) is an orthonormal basis of
\(W_j\).  Consequently, for every fixed \(j_0\in\Z\), 
\begin{equation}\label{eq:MRA-decomposition-current}
V_{j_0}=\bigoplus_{\ell\ge {j_0}}W_\ell,
\qquad
L^2(\R)=V_{j_0}\oplus\bigoplus_{\ell<{j_0}}W_\ell,
\end{equation}
where all sums are orthogonal.  If \(P_{j_0}\) and \(Q_j\) denote the orthogonal
projections onto \(V_{j_0}\) and \(W_j\), respectively, then
\begin{equation}\label{eq:projections-wavelet-expansion}
P_{j_0} f=
\sum_{k\in\Z}\ip{f}{\varphi_{{j_0},k}}\varphi_{{j_0},k}
=
\sum_{\ell\ge {j_0}}\sum_{k\in\Z}\ip{f}{\psi_{\ell,k}}\psi_{\ell,k},
\end{equation}
with convergence in \(L^2(\R)\).  In interval notation,
\[
P_{j_0} f=
\sum_{I\in\ddd_{j_0}}\ip{f}{\varphi_I}\varphi_I
=
\sum_{\ell\ge {j_0}}\sum_{I\in\ddd_\ell}\ip{f}{\psi_I}\psi_I.
\]
For compactly supported continuous functions one also has the approximation
property
\begin{equation}\label{eq:Pj-uniform-convergence}
\lim_{{j_0} \to-\infty}\|P_{j_0} f-f\|_{L^\infty(\R)}=0,
\end{equation}
The limit is \({j_0} \to-\infty\) because, with our indexing, the spaces \(V_{j_0}\) become finer as \({j_0}\) decreases.

\bigskip

We now specialize to compactly supported Daubechies wavelets.  Let \(N\ge1\)
and set
\[
M:=2N-1.
\]
Daubechies' construction gives a real low-pass filter
\(h=(h_0,\ldots,h_M)\), extended by zero outside \(\{0,\ldots,M\}\), such that
\begin{equation}\label{eq:Daub-low-pass-conditions}
\sum_{n=0}^{M}h_n=\sqrt2,
\qquad
\sum_{n\in\Z}h_nh_{n+2m}=\delta_{m,0}\quad(m\in\Z),
\qquad
h_0h_M\neq0.
\end{equation}
The associated scaling function \(\varphi\) is the normalized solution of the
refinement equation
\begin{equation}\label{eq:Daub-refinement}
\varphi(x)=\sqrt2\sum_{n=0}^{M}h_n\varphi(2x-n),
\qquad
\widehat\varphi(0)=1.
\end{equation}
Equivalently, if
\[
m_0(\xi):=\frac{1}{\sqrt2}\sum_{n=0}^{M}h_ne^{-2\pi i n\xi},
\]
then
\[
\widehat\varphi(\xi)=m_0(\xi/2)\widehat\varphi(\xi/2)
=\prod_{r=1}^{\infty}m_0(2^{-r}\xi),
\]
with the usual interpretation from refinement theory.  The high-pass filter is
\[
g_n:=(-1)^n h_{M-n},\qquad n=0,\ldots,M,
\]
and its symbol is
\[
m_1(\xi):=\frac{1}{\sqrt2}\sum_{n=0}^{M}g_ne^{-2\pi i n\xi}.
\]
The corresponding mother wavelet is
\begin{equation}\label{eq:Daub-wavelet}
\psi(x)=\sqrt2\sum_{n=0}^{M}g_n\varphi(2x-n),
\end{equation}
so that
\[
\widehat\psi(\xi)=m_1(\xi/2)\widehat\varphi(\xi/2).
\]
The quadrature mirror condition
\begin{equation}\label{eq:QMF}
|m_0(\xi)|^2+|m_0(\xi+\tfrac12)|^2=1,
\qquad \xi\in\R,
\end{equation}
yields the orthonormality of the integer translates of \(\varphi\) and the
orthonormal wavelet basis generated by \(\psi\). The order-\(N\) Daubechies 
low-pass symbol admits the standard spectral
factorization; see \cite{Dau88,Dau}.  More precisely, there exists a
\(1\)-periodic trigonometric polynomial \(q_N\) such that
\begin{equation}\label{eq:Daub-spectral-factorization}
m_0(\xi)
=
\left(\frac{1+e^{-2\pi i\xi}}{2}\right)^N q_N(\xi),
\end{equation}
and
\begin{equation}\label{eq:Daub-q-factorization}
|q_N(\xi)|^2
=
P_N\bigl(\sin^2(\pi\xi)\bigr),
\end{equation}
where
\begin{equation}\label{eq:Daub-polynomial}
P_N(y)
:=
\sum_{\ell=0}^{N-1}
\binom{N-1+\ell}{\ell}y^\ell.
\end{equation}
Consequently,
\begin{equation}\label{eq:Daub-modulus-factorization}
|m_0(\xi)|^2
=
\cos^{2N}(\pi\xi)\,
P_N\bigl(\sin^2(\pi\xi)\bigr).
\end{equation}
Since
\[
P_N(y)>0,
\qquad 0\le y\le1,
\]
the only real zeros of \(m_0\) are those forced by the factor
\(\cos^{2N}(\pi\xi)\); namely,
\begin{equation}\label{eq:Daub-symbol-zero-set}
m_0(\xi)=0
\quad\Longleftrightarrow\quad
\xi\equiv\frac12\pmod{\mathbb Z}.
\end{equation}
With the above normalization, both \(\varphi\) and \(\psi\) are supported on the
same interval:
\begin{equation}\label{eq:Daub-supports}
\supp\varphi=[0,M],
\qquad
\supp\psi=[0,M].
\end{equation}
Thus, for every interval \(J=[a,a+\lambda)\),
\[
\supp\varphi_J=[a,a+M\lambda],
\qquad
\supp\psi_J=[a,a+M\lambda].
\] 
For later reference, we collect the precise standing facts about Daubechies
wavelets that will be used in the sequel.  They are standard consequences of the
construction in \cite{Dau88}, \cite[Chapters~5--7]{Dau}, and
\cite[Chapter~7]{Mallat}; for regularity estimates of solutions of refinement
equations, see also Daubechies--Lagarias \cite{DL92}.

\begin{enumerate}[label=(D\arabic*)]
\item The functions \(\varphi\) and \(\psi\) are real-valued and compactly
supported.  Whenever they are continuous, the refinement equations
\eqref{eq:Daub-refinement} and \eqref{eq:Daub-wavelet} hold pointwise.

\item\label{A:supp} The support normalization is exactly
\eqref{eq:Daub-supports}.  In particular, \(\varphi\) and \(\psi\) vanish
outside \([0,M]\), and their interval-normalized copies have the supports stated
above.

\item\label{A:h0} The endpoint coefficients satisfy
\[
h_0\neq0,
\qquad
h_M\neq0,
\qquad
\text{and hence}\qquad g_0=h_M\neq0.
\]
This is already included in \eqref{eq:Daub-low-pass-conditions}; it is singled
out because it is the coefficient non-degeneracy needed near the left endpoint.

\item\label{A:moments} The Daubechies wavelet of order \(N\) has \(N\) vanishing moments:
\begin{equation}\label{eq:Daub-vanishing-moments}
\int_{\R}x^\ell\psi(x)\,dx=0,
\qquad
0\le \ell\le N-1.
\end{equation}
In particular,
\begin{equation}\label{eq:Daub-zero-mean}
\int_{\R}\psi(x)\,dx=0.
\end{equation}
We mainly use the zero mean identity \eqref{eq:Daub-zero-mean}; the first moment is used only in one
auxiliary observation.

\item\label{A:reg} The scaling function and the wavelet
have the same H\"older regularity \(\alpha(N)\).  The first values are
\[
\alpha(2)\approx0.550,
\quad
\alpha(3)\approx1.088,
\quad
\alpha(4)\approx1.618,
\quad
\alpha(5)\approx1.969,
\quad
\alpha(6)\approx2.189,
\]
and
\[
\alpha(N)\sim\left(1-\frac{\ln 3}{2\ln 2}\right)N
\approx0.2075\,N
\qquad (N\to\infty).
\]
Thus a Daubechies wavelet satisfying \(\psi\in C^1(\R)\) must have
\(N\ge3\), while \(\psi\in C^2(\R)\) requires \(N\ge6\). The main results of
this paper only require \(\psi\in C^1(\R)\), and hence \(N\ge3\); this is the
regularity used in the Calder\'on--Zygmund estimate of
Proposition~\ref{bded D}.  The central non-degeneracy statement
(Theorem~\ref{thm:notinV1}) needs only continuity, which holds for every
\(N\ge2\).  Together with \ref{A:supp}, continuity implies
\(\varphi(0)=\varphi(M)=\psi(0)=\psi(M)=0\).

\item\label{A:pointwise} Since \(\varphi\) and \(\psi\) are continuous, the finite
relations \eqref{eq:Daub-refinement} and \eqref{eq:Daub-wavelet} are pointwise
identities for every \(x\in\R\).  Indeed, the two sides are continuous functions
which agree in \(L^2\), hence almost everywhere, and therefore everywhere.
\end{enumerate}

All dilations and translations of \(\varphi\) and \(\psi\) in the rest of the
paper are understood in the interval normalization \eqref{eq:uJ-definition}.
Equivalently, wavelets indexed by \(\ddd_j\) are adapted to intervals of length
\(2^j\), while the standard convention \(2^{m/2}\psi(2^m x-k)\) is recovered by
setting \(m=-j\).

\subsection{Wavelets associated with generalized dyadic systems}

For a smooth compactly supported $f$ define the projection-type operators
attached to the general dyadic families,
\begin{equation}\label{def Pjbeta}
P^\beta_j(f)=\sum_{J\in\ddd^\beta_j}\pint{f,\fii_J}\,\fii_J,
\qquad P^0_j:=P_j .
\end{equation}
If $J\in\ddd_j^\beta$ and $J=I+x_j$ with $I\in\ddd_j$, then
$\fii_J=\Tr_{x_j}\fii_I$; the same identity holds for $\psi$. 
Recall that, given $\beta\in\{0,1\}^\Z$ , we have a family 
$\{x_j:\, j\in\Z\}$ associated to $\beta$ and defined by \eqref{betax}.

\begin{lem}\label{shift lemma}
For every $\beta\in\{0,1\}^\Z$ and every $j$,
\begin{equation}\label{eq shift lemma}
P^\beta_j=\Tr_{x_j}\,P^0_j\,\Tr_{-x_j}.
\end{equation}
\end{lem}

\bdem
For smooth compactly supported $f$,
\begin{align*}
P^\beta_j(f)
&=\sum_{J\in\ddd^\beta_j}\pint{f,\fii_J}\fii_J =\sum_{I\in\ddd_j}\pint{f,\Tr_{x_j}\fii_I}\,\Tr_{x_j}\fii_I \\ 
&=\Tr_{x_j}\sum_{I\in\ddd_j}\pint{\Tr_{-x_j}f,\fii_I}\fii_I =\Tr_{x_j}P^0_j\,\Tr_{-x_j}(f).
\end{align*}
Here $\Tr_{x_j}$ is unitary and
$\pint{f,\Tr_{x_j}\fii_I}=\pint{\Tr_{-x_j}f,\fii_I}$.
\edem

\begin{lem}\label{mi nombre es bon james bon}
If $\{\psi_I\}_{I\in\ddd}$ is an orthonormal basis of $\eledos$, then for every
$\beta\in\{0,1\}^\Z$ and every $r\in[1,2]$ the family
$\{\psi_J\}_{J\in r\ddd^\beta}$ is an orthonormal basis of $\eledos$.
\end{lem}

\bdem
Let $U_r h(x)=r^{-1/2}h(x/r)$. Then $U_r$ is unitary on $L^2(\R)$ and maps
$\{\psi_J:J\in\ddd^\beta\}$ onto $\{\psi_J:J\in r\ddd^\beta\}$. Hence it suffices to treat $r=1$.

\medskip

\textbf{Orthonormality.}
Take $J\in\ddd_j^\beta$ and $K\in\ddd_k^\beta$ with $k\ge j$, and write
$\psi_J=\Tr_{x_j}\psi_{J'}$, $\psi_K=\Tr_{x_k}\psi_{K'}$ with
$ J' \in\ddd_j$, $ K' \in\ddd_k$. Then
\begin{align*}
\pint{\psi_J,\psi_K}
&=\pint{\Tr_{x_j}\psi_{ J'},\Tr_{x_k}\psi_{ K'}} =\pint{\Tr_{x_j-x_k}\psi_{J'},\psi_{ K'}} .
\end{align*}
As $x_k-x_j=\sum_{\ell=j}^{k-1}2^{\ell}\beta_\ell\in 2^{j}\Z$ and
$ J'\in\ddd_j$ has length $2^{j}$, the translate
$\Tr_{x_j-x_k}\psi_{ J'}=\psi_{ J_1'}$ for some
$J_1' \in\ddd_j$. Hence
$\pint{\psi_J,\psi_K}=\pint{\psi_{J_1'},\psi_{ K'}}
=\delta_{J_1',K'}$. Since $J_1'\in\ddd_j$ and
$K'\in\ddd_k$, this can occur only if $j=k$. In that case
$x_j=x_k$, so $J_1'=J'$, and hence $J'=K'$. Therefore $J=K$. 
Thus $\{\psi_J\}_{J\in\ddd^\beta}$ is orthonormal.

\medskip

\textbf{A telescoping identity.}
Fix $j_0<j_1$. For every $j\le j_1$ we have
$\ddd_j^\beta=\Tr_{x_{j_1}}\ddd_j$. Therefore
\begin{align*}
\sum_{j_0\leq j < j_1}\ \sum_{J\in\ddd_j^\beta}\pint{f,\psi_J}\psi_J
&=\Tr_{x_{j_1}}\Big[\sum_{j_0\leq j < j_1}\ \sum_{I\in\ddd_j}
\pint{\Tr_{-x_{j_1}}f,\psi_I}\psi_I\Big] \\ 
&=\Tr_{x_{j_1}}\big(P_{j_0}-P_{j_1}\big)\Tr_{-x_{j_1}}f .
\end{align*}
Now $\Tr_{x_{j_1}}P_{j_1}\Tr_{-x_{j_1}}=P^\beta_{j_1}$ by the shift lemma. For
the coarser endpoint, $x_{j_1}-x_{j_0}\in 2^{j_0}\Z$ and the range of $P_{j_0}$
(the scale-$2^{j_0}$ approximation space) is invariant under translations by
$2^{j_0}\Z$; hence $\Tr_{x_{j_1}}P_{j_0}\Tr_{-x_{j_1}}
=\Tr_{x_{j_0}}P_{j_0}\Tr_{-x_{j_0}}=P^\beta_{j_0}$. We obtain $j_0 \leq j < j_1$
\begin{equation}\label{eq telescoping}
\sum_{j_0 \leq j < j_1}\ \sum_{J\in\ddd_j^\beta}\pint{f,\psi_J}\psi_J
=P^\beta_{j_0}f-P^\beta_{j_1}f .
\end{equation}

\medskip

\textbf{Completeness.}
We prove Parseval's identity for $f\in\cicom$ (a dense class).
Since $0\le x_{j_0}\le 2^{j_0}\to 0$ and $P_{j_0}\to \mathrm{Id}$ strongly in
$L^2(\R)$ as $j_0\to-\infty$ (a standard property of the multiresolution
analysis; compare \eqref{eq:Pj-uniform-convergence}),
\begin{align*}
\big\|P^\beta_{j_0}f-f\big\|
&\le\|\Tr_{-x_{j_0}}f-f\|
   +\|(P_{j_0}-\mathrm{Id})f\|
   +\|\Tr_{x_{j_0}}f-f\| \\ 
&\xrightarrow[j_0\to-\infty]{}0 ,
\end{align*}
so that $P^\beta_{j_0}f\to f$. Consequently
$\sum_{j < j_1}\sum_{J\in\ddd_j^\beta}\pint{f,\psi_J}\psi_J=f-P^\beta_{j_1}f$
and, by orthonormality,
\begin{equation}\label{eq parseval partial}
\big\|f-P^\beta_{j_1}f\big\|^2
=\sum_{j < j_1}\ \sum_{J\in\ddd_j^\beta}|\pint{f,\psi_J}|^2 .
\end{equation}
Finally $P^\beta_{j_1}f\to 0$ as $j_1\to+\infty$. Indeed,
\begin{align*}
\|P^\beta_{j_1}f\|^2
&=\|P_{j_1}\Tr_{-x_{j_1}}f\|^2 \\
&=\sum_{K\in\ddd_{j_1}}|\pint{f,\fii_{K+x_{j_1}}}|^2 .
\end{align*}
Here $\fii_{K+x_{j_1}}$ has $L^\infty$ norm
$2^{-j_1/2}\|\fii\|_\infty$ and support of length $(2N-1)2^{j_1}$.
For compactly supported $f$, only $O(N)$ terms are nonzero and each coefficient
is bounded by $\|f\|_1\,2^{-j_1/2}\|\fii\|_\infty$. Hence
\begin{equation*}
\|P^\beta_{j_1}f\|^2
\le O(N)\,\|f\|_1^2\,2^{-j_1}\|\fii\|_\infty^2
\longrightarrow0 .
\end{equation*}
Letting $j_1\to+\infty$ in \eqref{eq parseval partial} yields
\begin{equation*}
\sum_{J\in\ddd^\beta}|\pint{f,\psi_J}|^2=\|f\|^2,
\end{equation*}
i.e. Parseval's identity. Thus $\{\psi_J\}_{J\in\ddd^\beta}$ is complete.
\edem

We record Khintchine's inequality, which is used repeatedly.  Here
$\eps_J(t)$ denotes the Rademacher functions, indexed by $J$.

\begin{lem}[Khintchine]\label{Khintchine}
There exist $c,C>0$ such that, for every $\beta\in\{0,1\}^\Z$,
$r\in[1,2]$, $x\in\R$ and $f\in\cicom$,
\begin{align*}
c\Big(\sum_{J\in r\ddd^\beta}|\pint{f,\psi_J}|^2|\psi_J(x)|^2\Big)^{1/2}
&\le\int_0^1\Big|\sum_{J\in r\ddd^\beta}
\eps_J(t)\pint{f,\psi_J}\psi_J(x)\Big|\,dt \\ 
&\le C\Big(\sum_{J\in r\ddd^\beta}|\pint{f,\psi_J}|^2|\psi_J(x)|^2\Big)^{1/2}.
\end{align*}
\end{lem}

\medskip

\subsection{Rearrangement-invariant spaces and classical operators} \label{ris}

Let $X$ be a Banach space whose elements are (equivalent classes of) measurable functions on a measure space $(\Omega,d\mu)$. The functional space $X$ is called rearrangement invariant (r.i.) if it satisfies the following conditions \cite{BS} (see also \cite{Lo1}, \cite{Lo2} and \cite{Lo3}):
\begin{enumerate}
\item[(i)] If $f\in X$, and $g$ is a measurable function such that $|g|\leq |f|$ $\mu$-a.e., then $g\in X$ and $\|g\|_X\leq \|f\|_X$;
\item[(ii)] If $f,g\in X$ satisfy that 
\begin{align}
f_\mu^*(t)&=\inf\{s>0: \mu(\{x\in \R: |f(x)|>s\}) \leq t\}\nonumber \\
&=\inf\{s>0: \mu(\{x\in \R: |g(x)|>s\}) \leq t\}=g_\mu^*(t). \label{reor decre}
\end{align}
then $\|f\|_X=\|g\|_X$.
\end{enumerate}
From now on, we will consider r.i. spaces with respect to the Lebesgue measure. For these spaces, the upper and lower Boyd indices are defined as (\cite{Boyd} see also \cite [p.\ 149] {BS})  as follows: 
$$
\alpha_{X}:= \lim_{t \to \infty}\frac{\log {||D_t||_X}}{\log t} = \inf_{t>1} \frac{\log \|D_t\|_X}{\log t}\,
$$
and 
$$
\beta_{X}:= \lim_{t \to 0^+}\frac{\log {||D_t||_X}}{\log t}=\sup_{0<t<1}\frac{\log \|D_t\|_X}{\log t}.
$$
with   
$$
||D_t||_X=\sup_{||f||_X\le 1} ||D_t f||_X, 
$$
 the norm of the dilation operator $D_t f(s)= f(s/t)$. 

\medskip

The Lorentz-Shimogaki theorem (\cite{Lo3}, \cite{sh:sh} see also \cite [p.\ 154] {BS})   asserts that 
$$
M:X\longrightarrow X \mbox{ is bounded }\qquad\iff\qquad \alpha_X<1, 
$$
where $M$  is the classical  Hardy-Littlewood maximal operator
$$
Mf(x):=\sup_{x\in I}{\frac{1}{|I|}}\int_{I} |f(y)|dy,
$$
and the supremum is taken over all intervals $I$ containing $x\in \R$.

\medskip

Similarly, the classical Boyd theorem  shows  (\cite{Boyd}, \cite [p.\ 154] {BS})  that 
\begin{equation} \label{Boydthm}
H:X\longrightarrow X\qquad \mbox{is bounded }\qquad\iff\qquad  0 < \beta_X\leq  \alpha_X<1, 
\end{equation}
where $H$ is the {Hilbert transform}
$$
Hf(x):=\frac{1}{\pi} \lim_{\varepsilon\to 0^+} \int_{|x-y| > \varepsilon} \frac{f(y)}{x-y}\,dy, 
$$
whenever this limit exists almost everywhere. 

\medskip

A {Calder\'on-Zygmund} operator  $T$ on $\cS(\R)$ is an integral operator 
\begin{equation}  \label{IO}
Tf(x):=\int_{\R} K(x,y) f(y)dy,
\end{equation}
where the integral kernel $K$ satisfies that
\begin{equation} \label{CZ1}
|K(x,y) | \leq \frac{A}{|x-y|}, 
\end{equation}
\begin{equation} \label{CZ2}
\left|  \frac{\partial}{\partial x} K(x,y) \right| + \left| \frac{\partial}{\partial y}K(x,y)\right| \leq \frac{A}{(|x-y|)^2},
\end{equation}
and it  admits a bounded extension on $L^2(\R)$. We denote by $\czo{A}{B}$ the class of Calder\'on Zygmund operators associated to kernels $K$ that satisfy \eqref{CZ1} and \eqref{CZ2} with constant $A$, and their norm as operator in $\eledos$ is bounded by $B$. Moreover, the truncated operator $T_{\eps}$ is defined by
$$
T_{\eps} f(x)= \int_{|x-y|>\eps} K(x,y) f(y) dy,
$$
and the maximal operator associated with $T$ by:
$$
T^*f (x)= \sup_{\eps>0}|T_{\eps}f(x)|.
$$
For further information on these operators see \cite{Dau}, \cite{Gfks2}. Boyd also proved in \cite{Boyd} that for any Calder\'on-Zygmund operator $T$ it holds that:
\begin{equation} \label{BoydthmCZ}
0 < \beta_X\leq  \alpha_X<1 \qquad   \Longrightarrow  \qquad T:X\longrightarrow X \qquad \mbox{is bounded}.
\end{equation}

Moreover, for a fixed $X$, the norm of $T$ depends only on the constants $A$ and $B$ of the Calder\'on-Zygmund operator. The following classical result can be found in Chapter~9 of~\cite{Dau}.

\begin{pro}\label{bded D} 
Let $\psi\in \mathcal{C}^1_c(\mathbb R)$ be an orthonormal mother wavelet.
Then there exists a constant $A_\psi>0$, depending only on $\psi$, such that
for every $r\in[1,2]$, every $\beta\in\{0,1\}^{\mathbb Z}$, and every choice
of signs $\varepsilon_J\in\{-1,1\}$, the operator
\[
M_{\varepsilon}^{r,\beta}f
=
\sum_{J\in r\ddd^\beta}
\varepsilon_J\,
\langle f,\psi_J\rangle\psi_J
\]
is a Calder\'on--Zygmund operator in the class
$\czo{A_\psi}{1}$. Away from the diagonal, its kernel is
\begin{equation}\label{kernel}
K_{\varepsilon,r,\beta}(x,y)
=
\sum_{J\in r\ddd^\beta}
\varepsilon_J\,
\psi_J(x)\overline{\psi_J(y)}.
\end{equation}
\end{pro}

\subsubsection*{Standing hypothesis on the r.i. spaces}

Throughout this paper, unless otherwise stated, we assume that the rearrangement-invariant spaces $X$ under consideration are reflexive  (and taken with respect to the Lebesgue measure). For a rearrangement-invariant Banach function space this is equivalent to the requirement that both $X$ and its associate space $X'$ have absolutely continuous norm (see \cite[Cor. 4.4]{BS}). 
 In particular, $C_c^\infty(\R)$ is dense in both $X$ and $X'$. Recall that $X$ has absolutely continuous norm if, for every $f\in X$ and every sequence of measurable sets $E_n$ such that $E_n\conv \varnothing$ a.e., one has $\|f\chi_{E_n}\|_X\conv 0$ (see \cite[Cor.\ 5.6]{BS}). 
Under these hypotheses, the rearrangement-invariant spaces have the Fatou property (see \cite[Lemma \ 1.5]{BS}). 
The reflexivity hypothesis is not restrictive for our purposes, since there exist reflexive r.i. spaces with trivial Boyd indices.


\section{Calder\'on-type formula for the Hilbert transform} \label{C type formula}

The starting point is the classical Calderón reproducing principle.  In its
continuous form, and in the generalized formulations of Rubin and Shamir,
Calderón-type integrals built from dilated convolution kernels may represent
operators of the form
$$
        A I+B H,
$$
where \(H\) denotes the Hilbert transform
\cite{Ca,RubinShamir1995,Rubin1998}.  Thus, the appearance of the
Hilbert transform in this context is not a peculiarity of wavelets, but a
classical feature of one-dimensional Calderón reproducing formulae. 
We will discuss this classical part in the first subsection.

\medskip

However, we need to identify the dyadic,
wavelet-level mechanism through which this continuous Calderón phenomenon is
detected by the orthonormal basis generated by a compactly supported
Daubechies wavelet.  This leads  to
their representation through averages over sha operators that we will introduce 
in the second part of this section.

\subsection{Classical Calder\'on formula} \label{admissibility}

Given a function $f$, recall that
$$
f_t(x)={t}^{-1}f(x/t)\peso{and} \widetilde{f}(x)=f(-x).
$$ 

\begin{teo}\label{continuous wavelet hilbert} 
Let $f$ and $g$ be real-valued, compactly supported functions in $\eledos$ satisfying the admissibility condition
\begin{equation}\label{eq admisibilidad}
\int_\R \frac{|\widehat{f}(\w)\,\widehat{g}(\w)|}{|\w|}\,d\w<\infty.
\end{equation}
Then, for every $\phi\in\sw$,
\begin{equation}\label{eq calderon}
(\, A\,I_{\text{d}}+ B\,H \,)\phi (x)  =  \lim_{\eps \to 0^+}\ \int_\eps^\infty f_t*g_{t}*\phi (x) \ \frac{dt}{t},
\end{equation}
where the convergence is uniform in $x$. 
Moreover, the constants $A$ and $B$ are explicitly given in terms of $f$ and $g$, by any of the following expressions:
\begin{itemize}
\item [(i)]$A= \Preal(c)$ and $B=- \Pim(c)$ where $c\in \C$ given by
\begin{align} 
c= \int_{0}^{\infty} \ \widehat{f}(t)\ \widehat{g}(t) \ \frac{dt}{t} \label{eq c}.
\end{align}
\item[(ii)] The constants are given by:
 \begin{align} \label{lacon}
A=\lim_{R\to \infty} \int_{-R}^{R} \frac{1}{y} \int_0^y f*{g}(x) dx dy, \peso{ and }
B=\pi \int_0^{\infty} f*{g}(x) dx.
\end{align}
\end{itemize}

\end{teo}

If we assume that the limit on the right-hand side of \eqref{eq calderon} exists, then it is not difficult to check that it is invariant by translations and dilations. So, it has to be a  linear combination of the Hilbert transform and the identity. This shows that, besides the formal proof that the limit does exist, the key point in this theorem is the set of formulae for the constants $A$ and $B$. In the case of the Haar function, the constant was obtained using a combinatorial argument (see \cite{Hy}). This is not possible for a general function in $L^2(\R)$. To get the formulas for $A$ and $B$ we give two different proofs of \eqref{eq calderon}, one using Fourier transform, and the other without using Fourier transform.  Before proceeding to the proof, we will discuss a few technicalities. We start with the following definition.

\begin{fed} \label{the kernel}
Let   $f, g\in L^2(\R)$ and $\eps> 0$. We define $K_{\eps}:\R\to\R$ by
\begin{equation}\label{eq kernel}
K_{\eps}(x):=\int_{\eps}^{\infty} f_t* {g}_{t}( x )\ \frac{dt}{t}.
\end{equation}
\end{fed}

Using this definition, the equation \eqref{eq calderon} can be written as
$$
(\,A\, I_{\text{d}}+B \,H\,)\phi (x)  =  \lim_{\eps \to 0^+}\ K_\eps * \phi(x).
$$

\begin{rem}\label{comentarios varios}$\ $
In Theorem \ref{continuous wavelet hilbert} note that:
\begin{itemize}
\item[(i)] For any $\eps >0$ and any $x\in \R$, since $f,g\in L^2(\R)$, it holds that
\begin{equation}\label{integral en modulo}
\int_\eps^{\infty}  \left| f_t*{g}_{t} (x) \right| \frac{dt}{t}\leq \frac{1}{\eps} \|f\|_2\,\|g\|_2 <\infty.
\end{equation}
\item[(ii)] We can relax the hypothesis on $\phi$. Indeed, we can simply ask that $\phi$ and $\widehat{\phi}$ be integrable.
\end{itemize}
\EOE
\end{rem}

\begin{lem}\label{K segun Fourier}
Given $f,g\in L^2(\R)$ and $\eps>0$, the function $K_{\eps}$ belongs to $C_0(\R)$. Moreover,
\begin{equation}\label{eq K con Fourier}
K_{\eps}(x)=\int_{-\infty}^\infty \left(\int_\eps^{\infty} \ \widehat{f}(t\w)\ \widehat{g}(t\w)\  \frac{dt}{t}\right) e^{2\pi i x\w}\ d\w.
\end{equation}
\end{lem}
\bdem

Using the Fourier transform we obtain

\begin{align*}
K_{\eps}(x)
&=\int_\eps^{\infty} \int_{-\infty}^\infty  t^2\ \widehat{f}(t\w)\ \widehat{g}(t\w)\ e^{2\pi i\w x} d\w\, \frac{dt}{t^3}\\
&=\int_\eps^\infty  \int_{-\infty}^\infty  \ \widehat{f}(t\w)\ \widehat{g}(t\w)\ e^{2\pi i x\w}  \,\frac{d\w dt}{t}.
\end{align*}
Since the map $(\w,t) \mapsto t^{-1}|\widehat{f}(t\w)|\ |\widehat{g}(t\w)|$ is in $L^1((\eps,\infty)\times \R)$, using Fubini's theorem we get \eqref{eq K con Fourier}. As the innermost integral in \eqref{eq K con Fourier} belongs to $\eleuno$ as a function of $\w$, by the Riemann-Lebesgue lemma we also get that $K_{\eps}\in C_0(\R)$.
\edem

\subsubsection*{Proofs of Theorem \ref{continuous wavelet hilbert}}

\bdem[Proof of Theorem \ref{continuous wavelet hilbert} using Fourier]

Since $K_{\eps}\in C_0(\R)$, it defines a tempered distribution. Fix $\phi\in \sw$ and take $\eps>0$. By Lemma \ref{K segun Fourier} we get

\begin{align*}
K_{\eps}*\phi\,(x) &=\int_{-\infty}^\infty \left(\int_{-\infty}^\infty \int_{\eps}^{\infty}  \ \widehat{f}(t\w)\ \widehat{g}(t\w) \ \frac{dt}{t}\ 
e^{2\pi i(x-y)\w} \ d\w \right)\phi(y)\,dy\\
&=\int_{-\infty}^\infty \int_{\eps}^{\infty} \ \widehat{f}(t\w)\ \widehat{g}(t\w) \  \frac{dt}{t}\ \widehat{\phi}(\w)\, e^{2\pi i\w x} \ d\w \\
&=\left(\int_0^{\infty} \left(\int_{|\w| \eps}^{\infty}   \ \widehat{f}(t)\ \widehat{g}(t) \ \frac{dt}{t}\right)
\widehat{\phi}(\w)\, e^{2\pi i\w x}\ d\w\right.\\
&  \ \  +\left.\int_{-\infty}^0 \left(\int_{|\w| \eps}^{\infty}  \ \widehat{f}(-t)\ \widehat{g}(-t) \ \frac{dt}{t}\right)\widehat{\phi}(\w)\, e^{2\pi i\w x}\ d\w\right).
\end{align*}
Note that if $f,g\in L^2(\R)$,  then by the admissibility condition, $\ds\frac{1}{t} \ \widehat{f}(t\w)\ \widehat{g}(t\w)$ is integrable in $\R$. 
Hence,
\begin{equation}\label{eq limite a c}
\lim_{\eps\to 0^+} \int_{|\w| \eps}^{\infty}   \ \widehat{f}(\pm t)\ \widehat{g}(\pm t) \ \frac{dt}{t}=
\int_{0}^{\infty}  \ \widehat{f}(\pm t)\ \widehat{g}(\pm t) \ \frac{dt}{t}.
\end{equation}
Since $f$ and $g$ are real-valued, then
$$
\widehat{f}(-t)=\overline{\widehat{f}(t)}\peso{and}\widehat{g}(-t)=\overline{\widehat{g}(t)}.
$$
Therefore, taking into account constant $c$ expressed by \eqref{eq c}, we get
\begin{align}
\lim_{\eps\to 0^+\ }\  K_{\eps}*\phi\,(x) 
&= \left ( \overline{c} \int_{-\infty}^0 \widehat{\phi}(\w) \, e^{2\pi i\w x}\ d\w + c \int_0^{\infty} \widehat{\phi}(\w) \, e^{2\pi i\w x}\ d\w \right) \nonumber\\
&=\frac{{(c-\overline{c})}}{2} i  \int_{-\infty}^\infty -i\sgn(\w)\,\widehat{\phi}(\w)\, e^{2\pi i\w x}\ d\w + \frac{(\overline{c}+c)}{2}\ I_{\text{d}} \phi (x).
\label{eq hilbert mas identidad}
\end{align}
Thus, (i) is proved.  To see that this convergence is uniform, given $\eps>0$, let $K$ be a compact subset of $\R\setminus\{0\}$ such that
$$
\int_{K^c}|\widehat{\phi}(\w)|\,d\w<\eps.
$$
Since the convergence in \eqref{eq limite a c} is uniform for $|\w|$ in $K$, we get that the convergence  in \eqref{eq hilbert mas identidad} is uniform as well. 
\edem

\medskip

\bdem[Alternative derivation of the constants] 

The Fourier argument above has already established the existence and the
uniform convergence of the limit in \eqref{eq calderon}. We now give an alternative 
derivation of the equivalent expressions for the constants $A$
and $B$. Let 
$$
L=f*g
$$
and observe that $L_t=f_t*g_t$. Since $f$ and $g$ are compactly 
supported and belong to $L^2(\R)$, the function $L$ is integrable, continuous,
and compactly supported. Moreover, by the admissibility condition,
\begin{equation}\label{zeromeans}
\int_{\R}L(z)\,dz=0.
\end{equation}
Indeed, \(f,g\in L^1(\R)\), so that
$$
\widehat L(0)=\widehat f(0)\widehat g(0),
$$
and the continuity of
\(\widehat f(\omega)\widehat g(\omega)\), together with
\eqref{eq admisibilidad}, forces
\(\widehat f(0)\widehat g(0)=0\).
Fix $x\in\R$ and let $\phi\in C_c^\infty(\R)$. Then
\begin{align*}
K_{\eps}*\phi(x)
&=
\int_{\eps}^{\infty}f_t*g_t*\phi(x)\,\frac{dt}{t}=
\int_{\eps}^{\infty}L_t*\phi(x)\,\frac{dt}{t}\\
&=
\int_{\R}\phi(x-y)
\int_{\eps}^{\infty}L_t(y)\,\frac{dt}{t}\,dy\\
&= \int_{0}^\infty  \frac{ \phi(x-y)}{y} \int_0^{y/\eps} L(z) dz dy - \int_{-\infty}^0 \frac{\phi(x-y)}{y}   \int_{y/\eps}^0 L(z) dz dy.
\end{align*}
Since $\phi$ has compact support, there exists $R_0>0$ such that

\begin{align*}
K_{\eps}*\phi(x)
 &= \int_{0}^{R_0}  \frac{ \phi(x-y)}{y} \int_0^{y/\eps} L(z) dz dy - \int_{-{R_0}}^0 \frac{\phi(x-y)}{y}   \int_{y/\eps}^0 L(z) dz dy.
\end{align*}
Then
\begin{align*}
K_{\eps}*\phi(x)
&=
\int_0^{R_0}
\frac{\phi(x-y)-\phi(x)}{y}
\int_0^{y/\eps}L(z)\,dz\,dy
-
\int_{-{R_0}}^0
\frac{\phi(x-y)-\phi(x)}{y}
\int_{y/\eps}^0L(z)\,dz\,dy\\
&\quad
+\phi(x)
\left[
\int_0^{R_0}
\frac{1}{y}\int_0^{y/\eps}L(z)\,dz\,dy
-
\int_{-{R_0}}^0
\frac{1}{y}\int_{y/\eps}^0L(z)\,dz\,dy
\right].
\end{align*}
In the last term, changing variables $u=y/\eps$ gives
\[
\int_0^{R_0}
\frac{1}{y}\int_0^{y/\eps}L(z)\,dz\,dy
-
\int_{-{R_0}}^0
\frac{1}{y}\int_{y/\eps}^0L(z)\,dz\,dy
=
\int_{-{R_0}/\eps}^{{R_0}/\eps}
\frac{1}{u}\int_0^uL(z)\,dz\,du.
\]
If we set
\begin{equation}
A:=
\lim_{R\to\infty}
\int_{-R}^{R}
\frac{1}{y}\int_0^yL(z)\,dz\,dy.
\end{equation}
the term containing $\phi(x)$ converges to $A\phi(x)$ as $\eps\to 0$.
For the remaining term, since $L$ is compactly supported and
\eqref{zeromeans} holds,
\[
\int_0^{y/\eps}L(z)\,dz \longrightarrow \int_0^\infty L(z)\,dz.
\qquad (y\neq0),
\] 
Moreover, this convergence yields in $x$,
\[
\lim_{\eps\to0^+}K_{\eps}*\phi(x)
=
A\phi(x)
+
B\,H\phi(x).
\]
\edem

\subsection{Extension of Petermichl-Hyt\"onen decomposition} \label{extension of PH}

We next pass from the continuous Calder\'on formula to an averaged discrete 
formula over translated and dilated dyadic systems.  

\medskip

Let \(f,g\in L^2(\mathbb R)\) be real-valued compactly supported functions and assume 
that the pair \((f,\widetilde g)\), where \(\widetilde g(x)=g(-x)\), satisfies the 
admissibility condition \eqref{eq admisibilidad}.  If \(J=[a,a+\lambda)\), we 
keep the interval normalization

\begin{equation}\label{la psi J y la breve}
h_J(x)=\lambda^{-1/2}h\left(\frac{x-a}{\lambda}\right).
\end{equation}

\begin{teo}\label{discreto a continuo}
For every \(\phi\in\sw\), and positive integers $m,n$ it holds that
\[
\int_1^2
\int_{\{0,1\}^{\mathbb Z}}
\Sh_{m,n}^{f,g,r,\beta}\phi\,
d\mu(\beta)\,\frac{dr}{r}
=
\int_{2^{-m}}^{2^{n+1}}
f_t*\widetilde g_t*\phi\,\frac{dt}{t},
\]
where \(\mu\) is the product of fair Bernoulli measures (parameter \(1/2\)) on \(\{0,1\}^{\mathbb Z}\); with this choice the digit average below is uniformly distributed on \([0,1)\).  Moreover,
\begin{equation}\label{eq:discrete-continuous-average}
 \lim_{\eps \to 0^+}\int_\eps^\infty f_t* \widetilde  g_t*\phi (x)\,\frac{dt}{t}
 =
\lim_{\substack{m\to+\infty\\ n\to+\infty}}
 \sum_{j=-m}^n \int_1^2\int_{\{0,1\}^\Z}
 \sum_{J\in r\ddd^\beta_j} \pint{\phi,g_J} f_J(x)\,
 d\mu(\beta)\frac{dr}{r},
\end{equation}
where the convergence on both sides is uniform in \(x\).
\end{teo}

\begin{cor}\label{general average}
With the same hypotheses, for every \(\phi\in\sw\),
\begin{equation}\label{eq:general-average-Hilbert}
(AI_{\mathrm d}+BH)\phi(x)
=
\lim_{\substack{m\to+\infty\\ n\to+\infty}}
 \sum_{j=-m}^n \int_1^2\int_{\{0,1\}^\Z}
 \sum_{J\in r\ddd^\beta_j} \pint{\phi,g_J} f_J(x)\,
 d\mu(\beta)\frac{dr}{r},
\end{equation}
where \(A\) and \(B\) are the constants in Theorem~\ref{continuous wavelet hilbert} applied to the pair \((f, \widetilde g)\).  In particular,
\[
A=
\lim_{R\to\infty}
\int_{-R}^{R}
\frac1y\int_0^y(f* \widetilde  g)(x)\,dx\,dy,
\qquad
B=\pi\int_0^\infty(f* \widetilde  g)(x)\,dx .
\]
\end{cor}

\begin{proof}[Proof of Theorem~\ref{discreto a continuo}]
For fixed \(m,n\ge1\), define
\begin{equation}\label{eq chachacha truncated}
\Sh^{r,\beta}_{m,n}\phi(x)
=\sum_{j=-m}^n\sum_{J\in r\ddd^\beta_j}\pint{\phi,g_J}f_J(x).
\end{equation}
The dependence on the fixed pair \((f,g)\) is suppressed from the notation. Let \(J\in r\ddd_j^\beta\).  If \(u=2^{-j}x_j\), then
\[
J=r\big(2^j[k,k+1)+x_j\big)=r2^j\big([0,1)+k+u\big).
\]
Since the coordinates \(\beta_\ell\) are independent Bernoulli variables,
\[
u=\sum_{\ell<j}2^{\ell-j}\beta_\ell
\]
is uniformly distributed on \([0,1)\).  Consequently, for every integrable function \(F\),
\begin{equation}\label{eq:periodization-to-line}
\int_0^1\sum_{k\in\mathbb Z}F(k+u)\,du=\int_\mathbb R F(v)\,dv .
\end{equation}
Using \eqref{eq:periodization-to-line} and then setting \(t=2^j r\), we obtain
\begin{align*}
\int_1^2\int_{\{0,1\}^\Z}\Sh^{r,\beta}_{m,n}\phi(x)\,d\mu(\beta)\frac{dr}{r}
&=\int_{2^{-m}}^{2^{n+1}}\int_\mathbb R
\pint{\phi,g_{t([0,1)+v)}}f_{t([0,1)+v)}(x)\,dv\frac{dt}{t}  \\
&=\int_{2^{-m}}^{2^{n+1}}\int_\mathbb R\int_\mathbb R
\phi(y)g_{t([0,1)+v)}(y) f_{t([0,1)+v)}(x)\,dy\,dv\frac{dt}{t}.
\end{align*}
By Fubini's theorem and the interval normalization,
\begin{align*}
\int_1^2\int_{\{0,1\}^\Z}\Sh^{r,\beta}_{m,n}\phi(x)\,d\mu(\beta)\frac{dr}{r}
&=\int_\mathbb R\int_{2^{-m}}^{2^{n+1}}\int_\mathbb R
f\left(\frac{x}{t}-v\right)g\left(\frac{y}{t}-v\right)
\frac{dv\,dt}{t^2}\,\phi(y)\,dy  \\
&=\int_{2^{-m}}^{2^{n+1}} f_t* \widetilde  g_t*\phi(x)\,\frac{dt}{t}.
\end{align*}
Letting \(m,n\to\infty\) and using Theorem~\ref{continuous wavelet hilbert} proves the asserted identity and uniform convergence.  The corollary follows immediately from Theorem~\ref{continuous wavelet hilbert}.
\end{proof}


\section{Unconditionality and Boyd indices} \label{incon}

The main result of this section and of this paper is the following theorem.

\begin{teo}\label{UWB}
Let \(\psi\) be a compactly supported Daubechies mother wavelet satisfying \(\psi\in C^1(\R)\), and let $X$ be a reflexive rearrangement-invariant Banach function space on $\R$. 
The following statements are equivalent:
\begin{itemize}
\item[(i)] $0<\beta_X\leq \alpha_X<1$. 
\item[(ii)] The family $\{\psi_J\}_{J\in \ddd}$ is an unconditional basis for $X$.
\item[(iii)] The families $\{\psi_J\}_{J\in r\ddd^\beta}$ are unconditional bases for $X$ with uniform unconditional constant.
\item[(iv)] The Hilbert transform $H$ is bounded in $X$. 
\end{itemize}
\end{teo}

\medskip

The proof of this theorem is given in Section~\ref{proof of UWB}. It requires some technical lemmas, which are contained in the next subsections.

\subsection{Square functions}

Recall that, throughout the paper, \(\psi\) is a compactly supported Daubechies mother wavelet with
\[
\supp\psi=[0,M],\qquad M=2N-1,
\]
and, in the main results, \(\psi\in C^1(\mathbb R)\).  By Lemma~\ref{mi nombre es bon james bon}, each family \(\{\psi_J:J\in r\ddd^\beta\}\) is an orthonormal basis of \(L^2(\mathbb R)\).  Assume, for the moment, that for some \(r\in[1,2]\) and \(\beta\in\{0,1\}^{\mathbb Z}\) the same family is an unconditional Schauder basis of \(X\), with unconditional constant \(C_u\).
For \(f\in X\cap L^2\), the biorthogonal coefficient functional associated with \(\psi_J\) is
\[
\beta_J(f)=\pint{f,\psi_J}.
\]
Since \(\psi_J\in X'\), the map \(f\mapsto\pint{f,\psi_J}\) extends continuously to all of \(X\).  Using the identification \(X^*=X'\), the standard duality principle for unconditional bases gives that \(\{\psi_J:J\in r\ddd^\beta\}\) is also an unconditional basis of \(X'\), with the same unconditional constant.  We will use the following elementary form of this principle.

\begin{lem}\label{duality of UB} 
Let \((e_j)\) be an unconditional basis of a Banach space \(Y\), with biorthogonal functionals \((e_j^*)\).  If \(Y^*\) is the closed linear span of \((e_j^*)\), then \((e_j^*)\) is an unconditional basis of \(Y^*\), with the same unconditional constant.  In particular, under the standing assumptions on \(X\), unconditionality of the wavelet basis in \(X\) implies unconditionality of the dual wavelet basis in \(X'=X^*\).
\end{lem}

The unconditionality can be characterized by the uniform boundedness of martingale-transform type operators and by the associated square functions.

\begin{fed}
Given any choice of signs $\eps:=\{\varepsilon_J \}_{J\in r\ddd^\beta}$, $\varepsilon_J \in\{-1,1\}$, we define the operator $M_{\eps}^{r,\beta}$  by
\begin{equation}\label{Me}
M_\eps^{r,\beta} f:=\sum_{J\in r\mathcal{D}^{\beta}} \varepsilon_{J} \, \pint{f,\psi_J} \, {\psi}_{J}.
\end{equation}
\end{fed}

The following is a standard characterization of unconditional bases and the unconditional constant (see \cite[Ch. 1]{LZ}).

\begin{pro} \label{incondiM}
Let $X$ be a separable Banach function space on $\R$. The following statements are equivalent:
\begin{itemize}
\item[(i)] The family $\{\psi_J\}_{J\in r\ddd^{\beta}}$ is an unconditional basis in $X$ with unconditional constant $C>0$;
\item[(ii)]  For any choice of signs $\{\varepsilon_J \}_{J\in r\ddd^\beta}$, $\varepsilon_J \in\{-1,1\}$ we have that
\begin{equation}\label{eq wavelet Uconst 1}
\left\| M_\eps^{r,\beta} f \right\|_X \leq C \|f\|_X.
\end{equation}

\end{itemize}
\end{pro}

\begin{fed}
Given a function $\xi:\R\to\R$, we define the square function $S_{\xi}^{r,\beta}$ associated to the generalized dyadic families of intervals $r\ddd^{\beta}$ by
$$
S_{\xi}^{r,\beta} f (x):= \left( \sum_{J\in r\mathcal{D}^{\beta}}    |\pint{f,\psi_{J}}|^2  (\xi_{J}(x))^2 \right)^{1/2},
$$
for $f\in \mathcal{C}^{\infty}_c$.
\end{fed}

\begin{lem} \label{squaref} Let $X$ be a reflexive rearrangement-invariant Banach function space on $\R$. 
The following statements are equivalent:
\begin{itemize}
\item[(i)] $\{\psi_J\}_{J\in r\mathcal{D}^{\beta}}$ is an unconditional basis for $X$ and for $X'$.
\item[(ii)] There exists $C>0$ such that, for every $f\in C_c^\infty(\R)$, 
$$
 \left\|  S_{\psi}^{r,\beta} f \right\|_X \leq C\| f \|_X,
\quad\mbox{and}\quad
 \left\|  S_{\psi}^{r,\beta} f \right\|_{X'} \leq C \| f \|_{X'}.
$$
\item[(iii)] There exists $K>0$ such that, for every $f\in  C_c^\infty(\R)$,
$$
\frac{1}{K} \| f \|_X\leq \left\|  S_{\psi}^{r,\beta} f \right\|_X \leq K \| f \|_X,
$$
and
$$
\frac{1}{K} \| f \|_{X'}\leq \left\|  S_{\psi}^{r,\beta} f \right\|_{X'} \leq K \| f \|_{X'}.
$$
\end{itemize}
Moreover, the constants in these statements control each other quantitatively. In particular, the constants in $(ii)$ may be chosen in terms of the unconditional constant in $(i)$, the constant in $(iii)$ may be chosen in terms of the constant in $(ii)$, and the unconditional constants in $(i)$ are bounded in terms of the constant in $(iii)$.
\end{lem}

\bdem
$(i)\Rightarrow (ii)$ By Lemma  \ref{Khintchine}  (Khintchine's inequality) we get 
\begin{align*}
\left\|\left(\sum_{J\in r\mathcal{D}^{\beta}}  |\pint{f,\psi_{J}}|^2 (\psi_{J})^2 \right)^{1/2} \right\|_X 
&\approx  \left\|  \int_0^1 \sum_{J\in r\mathcal{D}^{\beta}}  \epsilon_{J} (t)\pint{f,\psi_{J}}  \psi_{J}\, dt \right\|_X   \\ 
& \leq  \int_0^1 \left\| \sum_{J\in r\mathcal{D}^{\beta}}   \epsilon_{J} (t)\pint{f,\psi_{J}}  \psi_{J}\right\|_X \,dt\leq C \| f \|_X \,. 
\end{align*}
In the last inequality we have used the hypothesis that $\{\psi_{J}\}_{J\in r\mathcal{D}^{\beta}}$ is an unconditional basis for $X$. By Lemma \ref{duality of UB}, the same system is an unconditional basis of $X'$, with the same unconditional constant and therefore
\begin{align*}
\left\|\left(\sum_{J\in r\mathcal{D}^{\beta}}  |\pint{g,\psi_{J}}|^2 (\psi_{J})^2 \right)^{1/2} \right\|_{X'}\leq C \| g \|_{X'} \,. 
\end{align*}

$(ii)\Rightarrow (iii)$  Let $f\in C_c^\infty(\R)$. Since $X'=X^*$ and $ C_c^\infty(\mathbb R)$ is dense in $X'$, we have
\begin{align*}
\|f\|_X
&=
\sup_{\substack{g\in  C_c^\infty(\R)\\ \|g\|_{X'}\le1}}
\left|
\sum_{J\in r\mathcal D^\beta}
\langle f,\psi_J\rangle\langle\psi_J,g\rangle
\right|\\
&\le
\sup_{\substack{g\in C_c^\infty(\R)\\ \|g\|_{X'}\le1}}
\sum_{J\in r\mathcal D^\beta}
|\langle f,\psi_J\rangle|\,|\langle g,\psi_J\rangle|\\
&=
\sup_{\substack{g\in  C_c^\infty(\R)\\ \|g\|_{X'}\le1}}
\int_\R
\sum_{J\in r\mathcal D^\beta}
|\langle f,\psi_J\rangle|\,|\langle g,\psi_J\rangle|
\psi_J(y)^2\,dy\\
&\le
\sup_{\substack{g\in C_c^\infty(\R)\\ \|g\|_{X'}\le1}}
\|S_\psi^{r,\beta}f\|_X
\|S_\psi^{r,\beta}g\|_{X'}\le
C\|S_\psi^{r,\beta}f\|_X.
\end{align*}
Here we have used  Parseval's identity in $L^2(\R)$, Cauchy--Schwarz in the index $J$, Hölder inequality for the pair $(X, X')$ and the upper square estimate in $X'$ from ii).
Moreover, since $(X')'=X$, the corresponding estimate in $X'$  follows in the same way.

\medskip

$(iii)\Rightarrow (i)$ 
Let $f\in C_c^\infty(\R)$. By
Lemma~\ref{mi nombre es bon james bon}, the family
$\{\psi_J\}_{J\in r\mathcal D^\beta}$ is an orthonormal basis of
$L^2(\R)$. Hence, for every choice of signs
$\varepsilon_J\in\{-1,1\}$, the series
\[
M_\varepsilon^{r,\beta}f
:=
\sum_{J\in r\mathcal D^\beta}
\varepsilon_J\langle f,\psi_J\rangle\psi_J
\]
converges in $L^2(\R)$. Proceeding as above, for every $g\in C_c^\infty(\R)$ we have
\begin{align*}
\left|
\left\langle M_\varepsilon^{r,\beta}f,g\right\rangle
\right|
&\leq
\sum_{J\in r\mathcal D^\beta}
|\langle f,\psi_J\rangle|\,
|\langle g,\psi_J\rangle|\\
&=
\int_\R
\sum_{J\in r\mathcal D^\beta}
|\langle f,\psi_J\rangle|\,
|\langle \psi_J,g\rangle|
\psi_J(y)^2\,dy\\
&\leq
\|S_\psi^{r,\beta}f\|_X
\|S_\psi^{r,\beta}g\|_{X'}\\
&\leq
K^2\|f\|_X\|g\|_{X'}.
\end{align*}
Since $C_c^\infty(\R)$ is dense in $X'$, the above estimate extends
to every $g\in X'$. Since $X$ is reflexive, $(X')^*=X$, and therefore
$M_\varepsilon^{r,\beta}f\in X$ and
$$
\|M_\varepsilon^{r,\beta}f\|_X\le K^2\|f\|_X.
$$
Thus $M_\varepsilon^{r,\beta}$ extends by density to a bounded operator
on $X$, with
\[
\|M_\varepsilon^{r,\beta}\|_{X\to X}\leq K^2,
\]
uniformly in the choice of signs. Since $X$ is reflexive,
the standard characterization of unconditional convergence
(see, for instance, \cite{LZ})
implies that $\{\psi_J\}_{J\in r\mathcal D^\beta}$ is an
unconditional basis of $X$. The same argument applied to $X'$
gives the corresponding conclusion in $X'$.
\edem

\begin{lem}\label{squaredos}
Let $I\subset\R$ be a bounded interval and assume that there is $\eta>0$ such
that
\[
        |\psi(x)|\ge \eta \qquad (x\in I).
\]
Then, for every $f\in\cicom$,
\[
\frac{1}{C_2}\,\big\|S^{r,\beta}_\psi f\big\|_X
\le\big\|S^{r,\beta}_{\chi_I}f\big\|_X
\le C_2\,\big\|S^{r,\beta}_\psi f\big\|_X .
\]
The constant depends on $I$, $\eta$, $\psi$ and the unconditionality constants,
but it is independent of $r$, $\beta$ and $f$.
\end{lem}

\bdem
The upper estimate is pointwise. Since $\chi_I=|I|^{-1/2}{\bf 1}_I$ and
$|\psi|\ge\eta$ on $I$, one has
\[
\chi_I(x)\le \frac{1}{\eta\sqrt{|I|}}|\psi(x)| \qquad (x\in\R).
\]
After transplantation to any $J\in r\ddd^\beta$, this gives
\[
        (\chi_I)_J^2\le \frac{1}{\eta^2|I|}\,\psi_J^2 .
\]
Consequently,
\[
        S^{r,\beta}_{\chi_I}f
        \le \frac{1}{\eta\sqrt{|I|}}S^{r,\beta}_{\psi}f,
\]
and the upper bound follows by taking the $X$-norm. The same pointwise estimate
will also be used below in the associate space $X'$.

For the lower estimate we use duality. Fix signs $\eps_J$ and $g\in\cicom$.
Using $\int(\chi_I)_J^2=1$ and Cauchy's inequality in the index $J$,
\begin{align*}
\Big|\int_\R\sum_J\eps_J\pint{f,\psi_J}\psi_J\,g\Big|
&\le\sum_J|\pint{f,\psi_J}|\,|\pint{g,\psi_J}|\\
&=\int_\R\sum_J|\pint{f,\psi_J}|\,|\pint{g,\psi_J}|\,(\chi_I)_J^2\\
&\le\int_\R S^{r,\beta}_{\chi_I}f\;S^{r,\beta}_{\chi_I}g .
\end{align*}
Hölder's inequality in the pair $(X,X')$, the upper estimate already proved in
$X'$, and Lemma~\ref{squaref} in $X'$ imply that the last expression is bounded
by
\[
        C\|S^{r,\beta}_{\chi_I}f\|_X\|g\|_{X'} .
\]
Taking the supremum over $\|g\|_{X'}\le1$ gives
\[
\Big\|\sum_J\eps_J\pint{f,\psi_J}\psi_J\Big\|_X
\lesssim \|S^{r,\beta}_{\chi_I}f\|_X
\]
for every choice of signs. Averaging over the signs and using
Lemma~\ref{Khintchine} gives
\[
        \|S^{r,\beta}_{\psi}f\|_X
        \lesssim \|S^{r,\beta}_{\chi_I}f\|_X .
\]
\edem

\begin{rem}\label{rem herramientas}
Lemma~\ref{squaredos} applies to every interval $I$ on which $\psi$ is separated
from zero. Hence, for any such good window,
$\|f\|_X\approx\|S^{r,\beta}_\psi f\|_X\approx\|S^{r,\beta}_{\chi_I}f\|_X$,
with constants uniform in $(r,\beta)$ under the standing assumption that the
unconditional constant $C_u$ of $\{\psi_J\}_{J\in r\ddd^\beta}$ is uniform in
$(r,\beta)$. This flexibility is crucial in Subsection~\ref{proof of TL}: each transferred
term is measured with an individual output window \(E_k\) and the corresponding
input window \(F_k\).

\EOE
\end{rem}

These lemmas also hold in the $L^p(u)$ spaces, where $u$ is a weight belonging to the $A_p$ class. 
Recall that  $u\in A_p$ if
\begin{equation}\label{defAp}
\sup_{I}\left(\frac{1}{|I|}\int_I u(x)dx\right) \left(\frac{1}{|I|} \int_I u^{-1/(p-1)}(x) dx \right)^{p-1}<\infty,
\end{equation}
where the supremum is considered over all intervals $I$ of the real line.
\begin{rem} \label{Lpu}
Lemari\'e proved in \cite{Le}  that a wavelet basis is unconditional in $L^p(u)$ if and only if $u\in A_p$. 
Therefore, Lemmas \ref{squaref} and \ref{squaredos} still hold true for $L^p(u)$, where $u\in A_p$. 

\end{rem}

\subsection{The main technical result}\label{sec:main-technical-result}

The purpose of this subsection is to prove the non-degeneracy statement needed
later to recover the Hilbert transform from the averaged sha operators.  The
argument is based on the Fourier description of the first fine-scale scaling
space.  No restriction on the translation parameter is needed beyond those imposed by compact support.
Throughout this subsection, \(\varphi\) and \(\psi\) are the compactly supported
Daubechies scaling function and wavelet introduced in
Subsection~\ref{subsec:wavelet-preliminaries}.  Thus
\[
\supp\varphi=\supp\psi=[0,M],
\qquad M=2N-1,
\]
and \(\psi\in C^1(\mathbb R)\).  For compactly supported functions
\(f,g\in L^2(\mathbb R)\), we write
\[
(f*g)(x):=\int_{\mathbb R}f(y)g(x-y)\,dy,
\qquad
\widetilde \psi(x):=\psi(-x).
\]
If \(I=[a,a+\lambda)\) is an interval, we use the normalization
\[
\psi_I(x)=\lambda^{-1/2}\psi\left(\frac{x-a}{\lambda}\right),
\qquad
\supp\psi_I=[a,a+M\lambda].
\]
For every dyadic interval \(I\), define
\begin{equation}\label{eq:crosscorr-interval}
(\psi_I* \widetilde \psi)(x)
=
\int_{\mathbb R}\psi_I(y)\psi(y-x)\,dy
\end{equation}
and
\begin{equation}\label{eq:defA-interval}
\mathcal A(I)
:=
\int_0^\infty(\psi_I* \widetilde \psi)(x)\,dx.
\end{equation}

\subsubsection{Reduction to a wavelet coefficient}

Define the integrated wavelet
\begin{equation}\label{eq:defPsi}
\Psi(y):=\int_{-\infty}^{y}\psi(t)\,dt.
\end{equation}
Since \(\int_{\mathbb R}\psi=0\), one also has
\begin{equation}\label{eq:defPsi-tail}
\Psi(y)=-\int_y^\infty\psi(t)\,dt.
\end{equation}

\begin{pro}\label{prop:Psi}
The function \(\Psi\) belongs to \(C^2(\mathbb R)\), satisfies
\[
\Psi'=\psi,
\]
and is supported in \([0,M]\).  Moreover, \(\Psi\not\equiv0\), and, since
\(N\ge2\),
\[
\int_{\mathbb R}\Psi(x)\,dx=0.
\]
\end{pro}

\begin{proof}
The fundamental theorem of calculus and the hypothesis \(\psi\in C^1\) give
\(\Psi\in C^2(\mathbb R)\) and \(\Psi'=\psi\).  If \(y\le0\), then the
integrand in \eqref{eq:defPsi} vanishes, whereas if \(y\ge M\),
\eqref{eq:defPsi-tail} gives \(\Psi(y)=0\).  Hence
\(\supp\Psi\subseteq[0,M]\).  Since \(\Psi'=\psi\not\equiv0\), the function
\(\Psi\) is not identically zero.

Finally, integration by parts gives
\[
\int_{\mathbb R}\Psi(x)\,dx
=
\int_0^M\Psi(x)\,dx
=
\bigl[x\Psi(x)\bigr]_0^M-
\int_0^M x\psi(x)\,dx.
\]
The boundary term vanishes, and the last integral is zero because the first
moment of a Daubechies wavelet of order \(N\ge2\) vanishes.
\end{proof}

\begin{lem}\label{lem:reduction}
For every dyadic interval \(I\),
\begin{equation}\label{eq:reduction-interval}
\mathcal A(I)
=
\int_{\mathbb R}\Psi(y)\psi_I(y)\,dy
=
\ip{\Psi}{\psi_I}.
\end{equation}
In particular, \(\mathcal A(I)\) is the wavelet coefficient of \(\Psi\)
corresponding to \(I\).  If \(I=[a,a+\lambda)\), then
\begin{equation}\label{eq:natural-support-restrictions}
\mathcal A(I)\ne0
\quad\Longrightarrow\quad
-M\lambda<a<M.
\end{equation}
\end{lem}

\begin{proof}
By \eqref{eq:crosscorr-interval},
\[
\mathcal A(I)
=
\int_0^\infty\int_{\mathbb R}
\psi_I(y)\psi(y-x)\,dy\,dx.
\]
The integral is absolutely convergent, since
\[
\int_0^\infty\int_{\mathbb R}
|\psi_I(y)\psi(y-x)|\,dy\,dx
\le
\|\psi_I\|_{L^1}\|\psi\|_{L^1}<\infty.
\]
Thus Fubini's theorem applies.  For fixed \(y\), the change of variables
\(u=y-x\) gives
\[
\int_0^\infty\psi(y-x)\,dx
=
\int_{-\infty}^{y}\psi(u)\,du
=
\Psi(y),
\]
and \eqref{eq:reduction-interval} follows. Since \(\supp\Psi\subseteq[0,M]\) and
\(\supp\psi_I=[a,a+M\lambda]\), the coefficient vanishes whenever these
supports meet at most at an endpoint.  Thus \(\mathcal A(I)\ne0\) implies
\(a+M\lambda>0\) and \(a<M\), which is exactly
\eqref{eq:natural-support-restrictions}.
\end{proof}

\subsubsection{Existence of a nonzero coefficient}

For \(j\ge1\) and \(k\in\mathbb Z\), set
\[
J_{-j,k}:=[k2^{-j},(k+1)2^{-j}).
\]
This notation agrees with the convention fixed in
\eqref{eq:wavelet-jk-current-convention}. By the properties of the MRA
we have that 
\begin{equation}\label{eq:equiv-notinV1}
\mathcal A(J_{-j,k})=0
\quad\text{for every } {j\ge2} \text{ and }k\in\mathbb Z
\quad\Longleftrightarrow\quad
\Psi\in V_{-1}.
\end{equation}
We will prove that this membership is impossible. The refinement identities give
\begin{equation}\label{eq:two-scale-fourier-new}
\widehat\varphi(\xi)
=m_0(\xi/2)\widehat\varphi(\xi/2),
\qquad
\widehat\psi(\xi)
=m_1(\xi/2)\widehat\varphi(\xi/2).
\end{equation}

\begin{lem}\label{lem:zeros}
One has
\[
m_0(\xi)=0
\quad\Longleftrightarrow\quad
\xi\equiv\frac12\pmod{1}.
\]
Consequently,
\[
\widehat\varphi(\xi)\ne0
\qquad (-1<\xi<1).
\]
\end{lem}

\begin{proof}
The description of the zero set of \(m_0\) is precisely
\eqref{eq:Daub-symbol-zero-set}.
Let \(|\xi|<1\). Then \(2^{-r}\xi\in(-\frac12,\frac12)\) for every
\(r\ge1\), so
\[
m_0(2^{-r}\xi)\neq0.
\]
If \(\widehat\varphi(\xi)=0\), iterating the first identity in
\eqref{eq:two-scale-fourier-new} would give
\[
\widehat\varphi(2^{-r}\xi)=0
\qquad\text{for every }r\ge0,
\]
contradicting
\[
\widehat\varphi(2^{-r}\xi)\longrightarrow\widehat\varphi(0)=1.
\]
Thus
\[
\widehat\varphi(\xi)\neq0,
\qquad -1<\xi<1.
\]
\end{proof}

\begin{lem}\label{lem:m1}
The function \(m_1\) is a nonzero, \(1\)-periodic trigonometric polynomial,
and
\[
|m_1(\xi)|=|m_0(\xi+\tfrac12)|.
\]
Consequently,
\[
m_1(\xi)=0
\quad\Longleftrightarrow\quad
\xi\in\mathbb Z.
\]
\end{lem}

\begin{proof}
Since \(g_n=(-1)^nh_{M-n}\) and \(M=2N-1\) is odd,
\[
m_1(\xi)
=
(-1)^M e^{-2\pi iM\xi}\overline{m_0(\xi+\tfrac12)}
=
-e^{-2\pi iM\xi}\overline{m_0(\xi+\tfrac12)}.
\]
Hence $m_1$ is a nonzero 1-periodic trigonometric polynomial and
$$
|m_1(\xi)|=|m_0(\xi+\tfrac12)|.
$$
The characterization of its zero set now follows from Lemma~\ref{lem:zeros}.
\end{proof}

The following standard Fourier characterization of a principal
shift-invariant space is the one-generator case of the general theory
developed in \cite{BDR}.

\begin{lem}\label{lem:V1}
For \(f\in L^2(\mathbb R)\), one has \(f\in V_{-1}\) if and only if
\begin{equation}\label{eq:Vminus1-Fourier-description}
\widehat f(\xi)
=
\mu(\xi/2)\widehat\varphi(\xi/2)
\end{equation}
for some \(1\)-periodic function \(\mu\in L^2(\mathbb T)\).
\end{lem}

\begin{proof}
The orthonormality of the integer translates of \(\varphi\) gives
\[
g\in V_0
\quad\Longleftrightarrow\quad
\widehat g(\xi)=\nu(\xi)\widehat\varphi(\xi)
\]
for some \(1\)-periodic \(\nu\in L^2(\mathbb T)\). Since
\(f\in V_{-1}\) precisely when \(f(x)=\sqrt2\,g(2x)\) for some
\(g\in V_0\),
\[
\widehat f(\xi)
=2^{-1/2}\nu(\xi/2)\widehat\varphi(\xi/2).
\]
Absorbing the factor \(2^{-1/2}\) into \(\nu\) proves the result.
\end{proof}

\begin{teo}\label{thm:notinV1}
The integrated wavelet \(\Psi\) does not belong to \(V_{-1}\). Consequently,
there exist \(j\ge2\) and \(k\in\mathbb Z\) such that
\begin{equation}\label{eq:nonzero-natural-coefficient}
\mathcal A(J_{-j,k})
=
\int_0^\infty(\psi_{J_{-j,k}}* \widetilde \psi)(x)\,dx
\ne0.
\end{equation}
Every such pair automatically satisfies
\begin{equation}\label{eq:natural-k-range}
-(M-1)\le k\le M2^j-1.
\end{equation}
\end{teo}

\begin{proof}
Since \(\Psi'=\psi\) and \(\Psi\) is compactly supported,
\[
\widehat\Psi(\xi)
=
\frac{\widehat\psi(\xi)}{2\pi i\xi}
=
\frac{m_1(\xi/2)\widehat\varphi(\xi/2)}{2\pi i\xi}.
\]
The singularity at the origin is removable because \(\widehat\psi\) is entire
and \(\widehat\psi(0)=0\).
Suppose that \(\Psi\in V_{-1}\). By Lemma~\ref{lem:V1}, there exists a
\(1\)-periodic \(\mu\in L^2(\mathbb T)\) such that
\[
\mu(\xi/2)\widehat\varphi(\xi/2)
=
\frac{m_1(\xi/2)\widehat\varphi(\xi/2)}{2\pi i\xi}
\qquad\text{for a.e. }\xi\in\mathbb R.
\]
Writing \(\eta=\xi/2\) and using Lemma~\ref{lem:zeros}, we may cancel
\(\widehat\varphi(\eta)\) on \((-1,1)\), obtaining
\begin{equation}\label{eq:mu-ratio}
\mu(\eta)=\frac{m_1(\eta)}{4\pi i\eta}
\qquad\text{for a.e. }\eta\in(-1,1).
\end{equation}
For almost every \(\eta\in(0,\frac12)\), both \(\eta\) and \(\eta-1\)
belong to \((-1,1)\). The periodicity of \(\mu\) and \(m_1\) gives
\[
\frac{m_1(\eta)}{4\pi i\eta}
=
\mu(\eta)
=
\mu(\eta-1)
=
\frac{m_1(\eta)}{4\pi i(\eta-1)}.
\]
Hence $m_1(\eta)=0$ for a.e. $\eta\in(0,\tfrac12)$, 
which contradicts Lemma~\ref{lem:m1}. Therefore \(\Psi\notin V_{-1}\).
The existence of a nonzero coefficient follows from
\eqref{eq:equiv-notinV1}. Applying
\eqref{eq:natural-support-restrictions} to \(J_{-j,k}\), whose length is
\(2^{-j}\), gives \(-M<k<M2^j\), and hence
\eqref{eq:natural-k-range}.
\end{proof}

\section{Proof of the main theorem}\label{proof of UWB}

This section is devoted to completing the proof of Theorem  \ref{UWB}.

\subsection{Uniform boundedness of  sha operators}\label{proof of TL}

Let \(M=2N-1\) be the right endpoint of \(\supp\psi\).  Fix a refinement
depth \(j\ge1\), corresponding to the interval scale \(-j\) in the convention of this paper, and define the natural index set
\begin{equation}\label{def Kjnatural}
\mathcal K_j^{\mathrm{nat}}
:=
\{-(M-1),-(M-2),\ldots,M2^j-1\}.
\end{equation}
This is exactly the range in which the descendant
\[
2^j\psi(2^j\cdot-k)=2^{j/2}\psi_{J_{-j,k}}
\]
can have nontrivial interaction with the primitive \(\Psi\); see
\eqref{eq:natural-k-range}.  Choose coefficients
\(\alpha_k\), \(k\in\mathcal K_j^{\mathrm{nat}}\), and set
\begin{equation}\label{def Xi}
\Xi(x)
=
2^j\sum_{k\in\mathcal K_j^{\mathrm{nat}}}
\alpha_k\,\psi(2^jx-k).
\end{equation}
The corresponding truncated operator is
\begin{equation}\label{eq sha xi}
\Sh^\Xi_{m,n}f
=
\sum_{i=-m}^{n}\sum_{J\in r\ddd_i^\beta}
\pint{f,\psi_J}\,\Xi_J.
\end{equation}

On the natural range \(\mathcal K_j^{\mathrm{nat}}\), a single good window cannot be used simultaneously for all $k$. 
We therefore associate a pair of good windows to each individual index $k$.

\begin{lem}\label{lem:individual-good-windows}
Let \(\psi\in C(\mathbb R)\) be nonzero and assume that
\[
\supp\psi=[0,M],
\qquad M>1.
\]
Fix \(j\ge1\). For every integer \(k\) satisfying 
\[
-M<k<2^jM,
\]
there exist open intervals \(E_k,F_k\subset(0,M)\) and a constant
\(\eta_k>0\) such that
\begin{equation}\label{eq:individual-window-relation}
F_k=\frac{k+E_k}{2^j}
\end{equation}
and
\begin{equation}\label{eq:individual-good-window-lower-bound}
|\psi(x)|\ge\eta_k
\qquad\text{for every }x\in E_k\cup F_k.
\end{equation}
\end{lem}

\begin{proof}
Let
\[
\Omega:=\{x\in(0,M):\psi(x)\ne0\}.
\]
Since \(\psi\) is continuous and \(\supp\psi=[0,M]\), the set \(\Omega\)
is open and dense in \((0,M)\).  For the fixed index \(k\), consider
\[
D_{j,k}:=(0,M)\cap(-k,2^jM-k).
\]
The inequalities \(-M<k<2^jM\) imply that \(D_{j,k}\) is a nonempty open
interval.  On this interval, both
\[
\Omega\cap D_{j,k}
\qquad\text{and}\qquad
(2^j\Omega-k)\cap D_{j,k}
\]
are open and dense.  Hence their intersection is nonempty.  Choose
\[
t_k\in D_{j,k}\cap\Omega\cap(2^j\Omega-k).
\]
Then
\[
\psi(t_k)\ne0,
\qquad
\psi\left(\frac{t_k+k}{2^j}\right)\ne0.
\]
By continuity, one can choose an open interval \(E_k\ni t_k\), sufficiently
small, so that
\[
E_k\subset D_{j,k},
\qquad
F_k:=\frac{k+E_k}{2^j}\subset(0,M),
\]
and \(\psi\) is separated from zero on both intervals.  Taking the smaller
of the two positive lower bounds gives \(\eta_k\).
\end{proof}

\begin{teo}\label{teo:sha-bounded-generic-window}
Let \(X\) be a reflexive rearrangement-invariant Banach function space on
\(\mathbb R\).  Assume that, uniformly in \(r\in[1,2]\) and
\(\beta\in\{0,1\}^{\mathbb Z}\), the wavelet systems
\[
\{\psi_J:J\in r\mathscr D^\beta\}
\]
are unconditional bases of \(X\).  Assume that \(\psi\in C(\mathbb R)\) and
\(\supp\psi=[0,M]\), where \(M>1\) is an integer.  Fix \(j\ge1\), and let 
\(\Xi\) be given by \eqref{def Xi}, with arbitrary coefficients
\(\alpha_k\), \(k\in\mathcal K_j^{\mathrm{nat}}\).

Then there exists a constant
\[
C=C(j,M,\alpha,\psi,X)
\]
such that, for every \(r,\beta,m,n\) and every finite wavelet sum \(f\),
\begin{equation}\label{eq final sha bound}
\|\Sh^\Xi_{m,n}f\|_X\le C\|f\|_X.
\end{equation}
The constant is independent of \(r,\beta,m,n\).
\end{teo}

\begin{proof}
Fix \(r\in[1,2]\), \(\beta\in\{0,1\}^{\mathbb Z}\), and
\(m,n\ge1\).  Throughout the proof, all implicit constants may depend on
\(j,M,\psi,X\), and on the coefficients \(\alpha_k\), but they will be
independent of \(r,\beta,m,n\).
For \(J\in r\mathscr D^\beta\), write
\[
J=[a_J,a_J+|J|).
\]
For every \(k\in\mathcal K_j^{\mathrm{nat}}\), define
\[
J_k
:=
\left[
a_J+k2^{-j}|J|,
a_J+(k+1)2^{-j}|J|
\right).
\]
At each fixed level, the generalized dyadic grid is a translate of the
corresponding dyadic lattice.  Hence \(J_k\) belongs to the same generalized
dyadic grid as \(J\), and
\[
\operatorname{lev}(J_k)=\operatorname{lev}(J)-j,
\qquad
|J_k|=2^{-j}|J|.
\]
Moreover, for each fixed \(k\), the map $J\longmapsto J_k$ is injective. We first compute the normalized dilate of \(\Xi\) associated with \(J\).
Using \eqref{def Xi}, we obtain
\begin{align*}
\Xi_J(x)
&=
|J|^{-1/2}
\Xi\left(\frac{x-a_J}{|J|}\right)\\
&=
2^j|J|^{-1/2}
\sum_{k\in\mathcal K_j^{\mathrm{nat}}}
\alpha_k
\psi\left(
2^j\frac{x-a_J}{|J|}-k
\right).
\end{align*}
Since
\[
|J_k|^{-1/2}=2^{j/2}|J|^{-1/2}
\]
and the left endpoint of \(J_k\) is
\(a_J+k2^{-j}|J|\), one has
\[
\psi_{J_k}(x)
=
2^{j/2}|J|^{-1/2}
\psi\left(
2^j\frac{x-a_J}{|J|}-k
\right).
\]
Consequently,
\[
\Xi_J
=
2^{j/2}
\sum_{k\in\mathcal K_j^{\mathrm{nat}}}
\alpha_k\psi_{J_k}.
\]
Substituting this identity into \eqref{eq sha xi} and interchanging the two
finite sums gives
\begin{equation}\label{eq:sha-decomposition-natural}
\Sh^\Xi_{m,n}f
=
2^{j/2}
\sum_{k\in\mathcal K_j^{\mathrm{nat}}}
\alpha_k\mathcal R_k f,
\end{equation}
where
\[
\mathcal R_k f
:=
\sum_{\substack{J\in r\mathscr D^\beta\\
-m\le\operatorname{lev}(J)\le n}}
\langle f,\psi_J\rangle\psi_{J_k}.
\]

We now estimate each operator \(\mathcal R_k\) separately.  Fix
\(k\in\mathcal K_j^{\mathrm{nat}}\), and let \(E_k,F_k\subset(0,M)\) be
the intervals supplied by
Lemma~\ref{lem:individual-good-windows}.  Thus
\begin{equation}\label{eq:individual-relation-used}
F_k=\frac{k+E_k}{2^j},
\end{equation}
and \(\psi\) is separated from zero on both \(E_k\) and \(F_k\).
Since \(J\mapsto J_k\) is injective and the functions
\(\{\psi_L:L\in r\mathscr D^\beta\}\) form an orthonormal system in
\(L^2(\mathbb R)\), the only nonzero wavelet coefficients of
\(\mathcal R_kf\) are
\[
\langle \mathcal R_kf,\psi_{J_k}\rangle
=
\langle f,\psi_J\rangle.
\]
Therefore,
\begin{align}
\bigl(
S_{\chi_{E_k}}^{r,\beta}
(\mathcal R_kf)(x)
\bigr)^2
&=
\sum_{\substack{J\in r\mathscr D^\beta\\
-m\le\operatorname{lev}(J)\le n}}
|\langle f,\psi_J\rangle|^2
(\chi_{E_k})_{J_k}(x)^2.
\label{eq:square-Rk-expanded}
\end{align}

We next compare the transplanted indicators appearing in
\eqref{eq:square-Rk-expanded}.  Recall that
\[
\chi_{E_k}=|E_k|^{-1/2}\mathbf 1_{E_k},
\qquad
\chi_{F_k}=|F_k|^{-1/2}\mathbf 1_{F_k}.
\]
Since
\[
|J_k|=2^{-j}|J|,
\qquad
|F_k|=2^{-j}|E_k|,
\]
the normalization factors satisfy
\[
|J_k|^{-1/2}|E_k|^{-1/2}
=
|J|^{-1/2}|F_k|^{-1/2}.
\]
On the other hand, by \eqref{eq:individual-relation-used},
\begin{align*}
a_{J_k}+|J_k|E_k
&=
a_J+k2^{-j}|J|+2^{-j}|J|E_k\\
&=
a_J+|J|\frac{k+E_k}{2^j}\\
&=
a_J+|J|F_k.
\end{align*}
Thus the supports and normalization constants coincide, and hence
\begin{equation}\label{eq:window-transplant-natural}
(\chi_{E_k})_{J_k}
=
(\chi_{F_k})_J.
\end{equation}
Combining \eqref{eq:square-Rk-expanded} and
\eqref{eq:window-transplant-natural}, we obtain the exact identity
\begin{equation}\label{eq:square-identity-Rk-natural}
S_{\chi_{E_k}}^{r,\beta}(\mathcal R_kf)
=
S_{\chi_{F_k}}^{r,\beta}
(P_{m,n}^{r,\beta}f),
\end{equation}
where
\[
P_{m,n}^{r,\beta}f
:=
\sum_{\substack{J\in r\mathscr D^\beta\\
-m\le\operatorname{lev}(J)\le n}}
\langle f,\psi_J\rangle\psi_J.
\]

Since \(\psi\) is separated from zero on \(E_k\), the lower estimate in
Lemma~\ref{squaredos}, together with Lemma~\ref{squaref}, gives a constant
\(C_{E_k}>0\) such that
\begin{equation}\label{eq:output-window-estimate}
\|\mathcal R_kf\|_X
\le
C_{E_k}
\bigl\|
S_{\chi_{E_k}}^{r,\beta}(\mathcal R_kf)
\bigr\|_X.
\end{equation}
Similarly, because \(\psi\) is separated from zero on \(F_k\), the upper
estimate in Lemma~\ref{squaredos}, followed by the upper square-function
estimate in Lemma~\ref{squaref}, gives a constant \(C_{F_k}>0\) such that
\begin{equation}\label{eq:input-window-estimate}
\bigl\|
S_{\chi_{F_k}}^{r,\beta}h
\bigr\|_X
\le
C_{F_k}\|h\|_X
\end{equation}
for every finite wavelet sum \(h\).  
The constants \(C_{E_k}\) and
\(C_{F_k}\) are independent of \(r\) and \(\beta\). It remains to control the coordinate projection
\(P_{m,n}^{r,\beta}\).  Let
\[
\mathcal I_{m,n}
:=
\left\{
J\in r\mathscr D^\beta:
-m\le\operatorname{lev}(J)\le n
\right\}
\]
and choose signs
\[
\varepsilon_J
=
\begin{cases}
 1,&J\in\mathcal I_{m,n},\\
-1,&J\notin\mathcal I_{m,n}.
\end{cases}
\]
Then
\[
2P_{m,n}^{r,\beta}-I
=
M_{\varepsilon}^{r,\beta}.
\]
If \(C_u\) denotes a uniform unconditionality constant for the systems
\(\{\psi_J:J\in r\mathscr D^\beta\}\), Proposition~\ref{incondiM} yields
\[
\|M_{\varepsilon}^{r,\beta}\|_{X\to X}\le C_u.
\]
Consequently,
\begin{equation}\label{eq:coordinate-projection-bound}
\|P_{m,n}^{r,\beta}f\|_X
\le
\frac{1+C_u}{2}\|f\|_X.
\end{equation}
In particular, this estimate is uniform in \(r,\beta,m,n\).
Using successively
\eqref{eq:output-window-estimate},
\eqref{eq:square-identity-Rk-natural},
\eqref{eq:input-window-estimate}, and
\eqref{eq:coordinate-projection-bound}, we obtain

\begin{align*}
\|\mathcal R_kf\|_X
&\le
C_{E_k}
\bigl\|
S_{\chi_{E_k}}^{r,\beta}(\mathcal R_kf)
\bigr\|_X
=
C_{E_k}
\bigl\|
S_{\chi_{F_k}}^{r,\beta}
(P_{m,n}^{r,\beta}f)
\bigr\|_X\\
&\le
C_{E_k}C_{F_k}
\|P_{m,n}^{r,\beta}f\|_X \leq
C_{E_k}C_{F_k}
\frac{1+C_u}{2}\|f\|_X.
\end{align*}
Thus, for each fixed
\(k\in\mathcal K_j^{\mathrm{nat}}\), there exists a constant \(C_k>0\),
independent of \(r,\beta,m,n\), such that
\begin{equation}\label{eq:Rk-uniform-bound}
\|\mathcal R_kf\|_X\le C_k\|f\|_X.
\end{equation}

We finally return to the decomposition
\eqref{eq:sha-decomposition-natural}.  Since no single good window works
simultaneously for all \(k\in\mathcal K_j^{\mathrm{nat}}\), the estimates
must be combined after treating the operators \(\mathcal R_k\) individually.
Using the homogeneity and subadditivity of the norm in \(X\), and the fact
that \(\mathcal K_j^{\mathrm{nat}}\) is finite, we obtain
\begin{align*}
\|\Sh^\Xi_{m,n}f\|_X
&=
\left\|
2^{j/2}
\sum_{k\in\mathcal K_j^{\mathrm{nat}}}
\alpha_k\mathcal R_kf
\right\|_X 
\le
2^{j/2}
\sum_{k\in\mathcal K_j^{\mathrm{nat}}}
|\alpha_k|\,
\|\mathcal R_kf\|_X\\
&\le
2^{j/2}
\left(
\sum_{k\in\mathcal K_j^{\mathrm{nat}}}
|\alpha_k|C_k
\right)
\|f\|_X.
\end{align*}
Therefore \eqref{eq final sha bound} holds with
\[
C
=
2^{j/2}
\sum_{k\in\mathcal K_j^{\mathrm{nat}}}
|\alpha_k|C_k.
\]
This constant may depend on \(j,M,\alpha,\psi,X\), but it is independent of
\(r,\beta,m,n\). The argument above was carried out for finite wavelet sums.  Since the wavelet
system is a Schauder basis of \(X\), finite wavelet sums are dense in \(X\).
Hence, for every \(r,\beta,m,n\), the operator
\(\Sh^\Xi_{m,n}\) extends uniquely to a bounded operator on \(X\), and the
same bound holds for the extension.
\end{proof}


\subsection{Proof of Theorem \ref{UWB}}

First, the equivalence \((i)\Longleftrightarrow(iv)\) is precisely Boyd's theorem
for the Hilbert transform on rearrangement-invariant spaces.  The implication
\((i)\Longrightarrow(ii)\) follows from Proposition~\ref{bded D} and
\eqref{BoydthmCZ}. Indeed, for every choice of signs
\(\varepsilon=\{\varepsilon_J\}_{J\in\ddd}\), the operator
\[
T_\varepsilon f
=
\sum_{J\in\ddd}
\varepsilon_J\langle f,\psi_J\rangle\psi_J
\]
is a Calder\'on--Zygmund operator with constants independent of
\(\varepsilon\). Hence, by \eqref{BoydthmCZ}, the family
\(\{T_\varepsilon\}\) is uniformly bounded on \(X\). This is exactly the
unconditionality of the standard wavelet basis \(\{\psi_J\}_{J\in\ddd}\) in
\(X\). This implication is also proved in \cite{So}.

We next prove \((ii)\Longrightarrow(iii)\).  It is enough to consider the case $r=1$. Indeed, by Lemma~\ref{mi nombre es bon james bon},  the systems associated with $r\mathcal D^\beta$ are obtained from those associated with $\mathcal D^\beta$ by dilation, and since $X$ is rearrangement invariant, the corresponding dilation operators and their inverses are uniformly bounded on $X$ for $r\in[1,2]$.
Hence, we can assume that $r=1$. By Lemma~\ref{duality of UB}, the
unconditionality of the standard wavelet basis in $X$ implies its
unconditionality in $X'$. Hence, Lemma~\ref{squaref} gives the upper
square-function estimates in both $X$ and $X'$. Fix $\beta\in\{0,1\}^{\mathbb Z}$, $j_0\in\mathbb Z$, and
$f\in C_c^\infty(\R)$. We claim that
\begin{equation}\label{eq:square-bound-translated-grid}
\left\|
\left(
\sum_{j\le j_0}
\sum_{J\in\ddd_j^\beta}
|\langle f,\psi_J\rangle|^2\psi_J^2
\right)^{1/2}
\right\|_X
\le C\|f\|_X,
\end{equation}
where $C$ depends only on the unconditional constant of
$\{\psi_J\}_{J\in\ddd}$. On the one hand, by Remark~\ref{simple translation},  there exists \(x\in\mathbb R\) such that
\(\ddd_j^\beta=\ddd_j+x\) for every \(j\le j_0\). 
If $J=I+x$, with $I\in\ddd_j$, then
\[
\psi_J=T_x\psi_I
\qquad\text{and}\qquad
\langle f,\psi_J\rangle
=
\langle T_{-x}f,\psi_I\rangle.
\]
Therefore,
\[
\left(
\sum_{j\le j_0}
\sum_{J\in\ddd_j^\beta}
|\langle f,\psi_J\rangle|^2\psi_J^2
\right)^{1/2}
=
T_x
\left(
\sum_{j\le j_0}
\sum_{I\in\ddd_j}
|\langle T_{-x}f,\psi_I\rangle|^2\psi_I^2
\right)^{1/2}.
\]
Now, using translation invariance of rearrangement-invariant norms, 
and Lemma~\ref{squaref} for the standard dyadic
grid, we obtain
\begin{align*}
\left\|
\left(
\sum_{j\le j_0}
\sum_{J\in\ddd_j^\beta}
|\langle f,\psi_J\rangle|^2\psi_J^2
\right)^{1/2}
\right\|_X
&=
\left\|
T_x \left( 
\sum_{j\le j_0}
\sum_{I\in\ddd_j}
|\langle T_{-x}f,\psi_I\rangle|^2\psi_I^2
\right)^{1/2}
\right\|_X \\
&= \left\|
 \left( 
\sum_{j\le j_0}
\sum_{I\in\ddd_j}
|\langle T_{-x}f,\psi_I\rangle|^2\psi_I^2
\right)^{1/2}
\right\|_X \\
&\le
\|S_\psi(T_{-x}f)\|_X \le
C\|T_{-x}f\|_X \\
&=
C\|f\|_X.
\end{align*}

By the Fatou property of $X$, letting $j_0\to\infty$ gives
\begin{equation}\label{eq:square-bound-translated-grid-full}
\|S_\psi^{1,\beta}f\|_X
=
\left\|
\left(
\sum_{j\in\mathbb Z}
\sum_{J\in\ddd_j^\beta}
|\langle f,\psi_J\rangle|^2\psi_J^2
\right)^{1/2}
\right\|_X
\le C\|f\|_X.
\end{equation}
The same argument applied in $X'$ gives
\begin{equation}\label{eq:square-bound-dual-translated-grid-full}
\|S_\psi^{1,\beta}g\|_{X'}
\le C\|g\|_{X'},
\qquad
g\in  C_c^\infty(\R).
\end{equation}

Thus condition $(ii)$ of Lemma~\ref{squaref} holds for the system
$\{\psi_J\}_{J\in\ddd^\beta}$, with a constant independent of $\beta$.
By Lemma~\ref{squaref}, this system is therefore an unconditional basis
of $X$. Moreover, by the proof of Lemma~\ref{squaref}, its unconditional
constant is bounded in terms of $C$ only, and is therefore independent of
$\beta$. 

Finally, by the reduction to $r=1$ explained above, the same conclusion
holds for $\{\psi_J\}_{J\in r\ddd^\beta}$, uniformly in
$r\in[1,2]$ and $\beta$. This proves $(iii)$.

\medskip

It remains to prove \((iii)\Longrightarrow(iv)\).  Assume that, for every
\(r\in[1,2]\) and every \(\beta\in\{0,1\}^{\mathbb Z}\), the system
\[
\{\psi_J:J\in r\ddd^\beta\}
\]
is an unconditional basis of \(X\), and that the corresponding unconditional
constants are uniformly bounded.
By Theorem~\ref{thm:notinV1}, there exist  \(j\ge2\) and
\(k_0\in\mathbb Z\) such that, for
\[
J_{-j,k_0}=[k_02^{-j},(k_0+1)2^{-j}),
\]
one has
\begin{equation}\label{eq:chosen-nonzero-coefficient}
\mathcal A(J_{-j,k_0})
=
\int_0^\infty(\psi_{J_{-j,k_0}}* \widetilde \psi)(x)\,dx
\ne0.
\end{equation}
Moreover,
\[
k_0\in\mathcal K_j^{\mathrm{nat}}
=
\{-(M-1),\ldots,M2^j-1\}.
\]
Define the single descendant
\begin{equation}\label{eq:Xi-definition-proof-UWB}
\Xi(x):=2^j\psi(2^jx-k_0).
\end{equation}
Since
\[
2^j\psi(2^jx-k_0)=2^{j/2}\psi_{J_{-j,k_0}}(x),
\]
we obtain
\begin{equation}\label{eq:B-Xi-nonzero-proof-UWB}
B_\Xi^0
:=
\int_0^\infty(\Xi* \widetilde \psi)(x)\,dx
=
2^{j/2}\mathcal A(J_{-j,k_0})
\ne0.
\end{equation}

For \(m,n\ge1\), \(r\in[1,2]\), and
\(\beta\in\{0,1\}^{\mathbb Z}\), define the truncated sha operator
associated with the pair \((\psi,\Xi)\) by
\begin{equation}\label{eq:truncated-sha-Xi-proof-UWB}
\Sh_{m,n}^{\Xi,r,\beta}f
=
\sum_{i=-m}^{n}
\sum_{J\in r\ddd_i^\beta}
\langle f,\psi_J\rangle\,\Xi_J.
\end{equation}
Theorem~\ref{teo:sha-bounded-generic-window}, applied with
\(\alpha_{k_0}=1\) and all remaining coefficients equal to zero, gives a
constant \(C_\Xi>0\), independent of \(r,\beta,m,n\), such that
\begin{equation}\label{eq:uniform-sha-Xi-proof-UWB}
\|\Sh_{m,n}^{\Xi,r,\beta}f\|_X
\le C_\Xi\|f\|_X.
\end{equation}
The estimate extends from finite wavelet sums to every \(f\in X\) by density.
Set
\begin{equation}\label{eq:averaged-sha-Xi-proof-UWB}
\mathcal T_{m,n}f
:=
\int_1^2
\int_{\{0,1\}^{\mathbb Z}}
\Sh_{m,n}^{\Xi,r,\beta}f\,
 d\mu(\beta)\,\frac{dr}{r}.
\end{equation}
Since \(\mu\) is a probability measure,
\eqref{eq:uniform-sha-Xi-proof-UWB} implies
\begin{equation}\label{eq:averaged-sha-Xi-bound-proof-UWB}
\|\mathcal T_{m,n}f\|_X
\le C_\Xi\log2\,\|f\|_X,
\qquad f\in X.
\end{equation}

The function \(\Xi\) is a compactly supported \(C^1\) wavelet descendant and
has zero mean.  The same is true of \(\widetilde\psi\).  Near the origin,
\(\widehat\Xi(\omega)\widehat{\widetilde \psi}(\omega)=O(\omega^2)\),
whereas integration by parts gives \(O(|\omega|^{-2})\) for the product at
infinity.  Hence the pair \((\Xi,\widetilde \psi)\) satisfies the admissibility
condition \eqref{eq admisibilidad}.  Corollary~\ref{general average}, applied with
\(f=\Xi\) and \(g=\psi\), yields, for every \(\phi\in\sw\),
\begin{equation}\label{eq:averaged-sha-Xi-limit-proof-UWB}
\lim_{\substack{m\to\infty\\n\to\infty}}
\mathcal T_{m,n}\phi
=
A_\Xi\phi+B_\Xi H\phi
\end{equation}
in the sense of tempered distributions, where
\[
A_\Xi
=
\lim_{R\to\infty}
\int_{-R}^{R}
\frac1y\int_0^y(\Xi* \widetilde \psi)(x)\,dx\,dy,
\qquad
B_\Xi
=
\pi\int_0^\infty(\Xi*\widetilde \psi)(x)\,dx.
\]
By \eqref{eq:B-Xi-nonzero-proof-UWB}, \(B_\Xi=\pi B_\Xi^0\ne0\).
We now pass the uniform \(X\)-bound to the limit.  Let \(\phi\in\sw\).  For
every \(g\in X'\cap\sw\), \eqref{eq:averaged-sha-Xi-bound-proof-UWB}
gives
\[
\left|
\left\langle\mathcal T_{m,n}\phi,g\right\rangle
\right|
\le
C_\Xi\log2\,\|\phi\|_X\|g\|_{X'}.
\]
Passing to the distributional limit and using
\eqref{eq:averaged-sha-Xi-limit-proof-UWB}, we obtain
\[
\left|
\left\langle A_\Xi\phi+B_\Xi H\phi,g\right\rangle
\right|
\le
C_\Xi\log2\,\|\phi\|_X\|g\|_{X'}.
\]
Since $\mathcal S(\R)\cap X'$ is dense in $X'$, the preceding estimate
extends to every $g\in X'$. Thus $A_\Xi\phi+B_\Xi H\phi$ defines a bounded
linear functional on $X'$. Since $X$ is reflexive, $(X')^*=X$, and therefore
\[
\|A_\Xi\phi+B_\Xi H\phi\|_X
\le
C_\Xi\log 2\,\|\phi\|_X.
\]
Consequently,
\[
\|H\phi\|_X
\le
\frac{C_\Xi\log2+|A_\Xi|}{|B_\Xi|}\,\|\phi\|_X,
\qquad \phi\in\sw.
\]
Since $\sw\cap X$ is dense in $X$, the Hilbert transform extends uniquely
to a bounded operator on $X$. This proves $(iv)$ and completes the proof of
Theorem~\ref{UWB}.

\section{Norm convergence}\label{convergencia}

We finish by recording the norm convergence of the averaged truncated sha
operators.  The formulation below is adapted to the natural index range and to
the individual good windows of Lemma~\ref{lem:individual-good-windows}.
Throughout this section, \(\psi\) is a compactly supported Daubechies wavelet
of class \(C^1\), as in Theorem~\ref{UWB}.

\bigskip

Fix a refinement depth \(j\ge1\), corresponding to interval scale \(-j\), and set
\[
\mathcal K_j^{\mathrm{nat}}
=
\{-(M-1),\ldots,M2^j-1\}.
\]
For coefficients \(\alpha_k\), \(k\in\mathcal K_j^{\mathrm{nat}}\), let
\begin{equation}\label{eq:Xi-section6}
\Xi(x)
=
2^j\sum_{k\in\mathcal K_j^{\mathrm{nat}}}
\alpha_k\psi(2^jx-k).
\end{equation}
For \(m,n\ge1\), \(r\in[1,2]\), and
\(\beta\in\{0,1\}^{\mathbb Z}\), define
\[
\Sh_{m,n}^{\Xi,r,\beta}f
=
\sum_{i=-m}^{n}
\sum_{J\in r\ddd_i^\beta}
\langle f,\psi_J\rangle\,\Xi_J
\]
and set
\begin{equation}\label{eq:Tmn-section6}
T_{m,n}f
:=
\int_1^2\int_{\{0,1\}^{\mathbb Z}}
\Sh_{m,n}^{\Xi,r,\beta}f\,
 d\mu(\beta)\frac{dr}{r}.
\end{equation}
As observed in the proof of Theorem~\ref{discreto a continuo}, for test
functions,
\begin{equation}\label{eq:averaged-truncated-sha-continuous-scale}
T_{m,n}f
=
\int_{2^{-m}}^{2^{n+1}}
\Xi_t*\widetilde\psi_t*f\,\frac{dt}{t},
\end{equation}
where \(\widetilde\psi(x)=\psi(-x)\).
We work with either of the following two classes of spaces:
\begin{itemize}
\item[(a)] \(X=L^p(u)\), where \(1<p<\infty\) and \(u\in A_p\);
\item[(b)] \(X\) is a reflexive rearrangement-invariant Banach function
space on \(\mathbb R\) satisfying
\[
0<\beta_X\le\alpha_X<1.
\]
\end{itemize}
In both cases, \(X\) has absolutely continuous norm,
\( C_c^\infty(\mathbb R)\) is dense in \(X\), and the Hilbert
transform is bounded on \(X\).  Moreover, the wavelet systems
\(\{\psi_J:J\in r\ddd^\beta\}\) are unconditional bases of \(X\), with
constants independent of \(r\in[1,2]\) and \(\beta\).  In the
rearrangement-invariant case this is Theorem~\ref{UWB}; in the weighted case
it follows from Lemari\'e's theorem and the standard weighted theory.  By
Remark~\ref{Lpu}, the good-window estimates used below remain valid in the
weighted setting.

\begin{teo}
\label{teo:norm-convergence-sha}
Let \(X\) be one of the spaces described above, and let \(\Xi\) be given by
\eqref{eq:Xi-section6}.  Then, for every \(f\in X\),
\begin{equation}\label{eq:norm-convergence-main}
T_{m,n}f
\longrightarrow
(A_\Xi I_{\mathrm d}+B_\Xi H)f
\qquad\text{in the norm of }X,
\end{equation}
as \(m,n\to\infty\), where
\[
A_\Xi
=
\lim_{R\to\infty} \int_{-R}^{R}
\frac1y\int_0^y(\Xi*\widetilde\psi)(x)\,dx\,dy,
\qquad
B_\Xi
=
\pi\int_0^\infty(\Xi*\widetilde\psi)(x)\,dx.
\]
\end{teo}

\begin{proof}
We first prove the result for
\(f=\phi\in C_c^\infty(\mathbb R)\).  Fix
\(r\in[1,2]\) and \(\beta\in\{0,1\}^{\mathbb Z}\).  For each
\(k\in\mathcal K_j^{\mathrm{nat}}\), let \(E_k,F_k\) be the individual
good windows supplied by Lemma~\ref{lem:individual-good-windows}.

Let \(\Lambda\subset\mathbb Z\) be a finite set of levels, and define
\[
\mathcal R_{k,\Lambda}^{r,\beta}h
:=
\sum_{i\in\Lambda}
\sum_{J\in r\ddd_i^\beta}
\langle h,\psi_J\rangle\psi_{J_k}.
\]
The proof of Theorem~\ref{teo:sha-bounded-generic-window}, applied only to
levels in \(\Lambda\), gives
\begin{equation}\label{eq:section6-individual-level-bound}
\|\mathcal R_{k,\Lambda}^{r,\beta}h\|_X
\lesssim_k
\left\|
\left(
\sum_{i\in\Lambda}
\sum_{J\in r\ddd_i^\beta}
|\langle h,\psi_J\rangle|^2
(\chi_{F_k})_J^2
\right)^{1/2}
\right\|_X.
\end{equation}
Consequently,
\begin{equation}\label{eq:section6-tail-bound}
\left\|
\sum_{i\in\Lambda}
\sum_{J\in r\ddd_i^\beta}
\langle h,\psi_J\rangle\Xi_J
\right\|_X
\le
C\sum_{k\in\mathcal K_j^{\mathrm{nat}}}
|\alpha_k|
\left\|
\left(
\sum_{i\in\Lambda}
\sum_{J\in r\ddd_i^\beta}
|\langle h,\psi_J\rangle|^2
(\chi_{F_k})_J^2
\right)^{1/2}
\right\|_X,
\end{equation}
where \(C\) is independent of \(\Lambda,r,\beta\) and \(h\).
For \( {i_0} \ge1\), let 
\[
\Lambda_{i_0} :=\{i\in\mathbb Z:|i|\ge {i_0} \}
\]
and define
\[
R_{{i_0} ,k}^{r,\beta}\phi(x)
:=
\left(
\sum_{i\in\Lambda_{i_0} }
\sum_{J\in r\ddd_i^\beta}
|\langle\phi,\psi_J\rangle|^2
(\chi_{F_k})_J(x)^2
\right)^{1/2}.
\]
For almost every \(x\), the full square-function series is finite, and hence
\[
R_{{i_0} ,k}^{r,\beta}\phi(x)\longrightarrow0
\qquad({i_0} \to\infty).
\]
Moreover,
\[
0\le R_{{i_0} ,k}^{r,\beta}\phi
\le
S_{\chi_{F_k}}^{r,\beta}\phi.
\]
By Lemma~\ref{squaredos} and the square-function estimates,
\(S_{\chi_{F_k}}^{r,\beta}\phi\in X\).  Since \(X\) has absolutely
continuous norm, the dominated convergence property for Banach function spaces
gives
\begin{equation}\label{eq:section6-tail-goes-zero}
\|R_{{i_0} ,k}^{r,\beta}\phi\|_X
\longrightarrow0
\qquad({i_0} \to\infty).
\end{equation}

Let \(m_0,m_1,n_0,n_1\to\infty\).  The difference
\[
\Sh_{m_1,n_1}^{\Xi,r,\beta}\phi
-
\Sh_{m_0,n_0}^{\Xi,r,\beta}\phi
\]
is a sum over levels contained in \(\Lambda_{i_0}\), where
\({i_0} \to\infty\) with
\(\min\{m_0,m_1,n_0,n_1\}\).  Since the index set
\(\mathcal K_j^{\mathrm{nat}}\) is finite,
\eqref{eq:section6-tail-bound} and
\eqref{eq:section6-tail-goes-zero} imply
\begin{equation}\label{eq:section6-fixed-grid-cauchy}
\left\|
\Sh_{m_1,n_1}^{\Xi,r,\beta}\phi
-
\Sh_{m_0,n_0}^{\Xi,r,\beta}\phi
\right\|_X
\longrightarrow0.
\end{equation}

Theorem~\ref{teo:sha-bounded-generic-window}, and its weighted analogue
obtained from Remark~\ref{Lpu}, also give the uniform estimate
\begin{equation}\label{eq:section6-uniform-bound}
\|\Sh_{m,n}^{\Xi,r,\beta}\phi\|_X
\le C\|\phi\|_X,
\end{equation}
where \(C\) is independent of \(m,n,r,\beta\).  Minkowski's integral
inequality, \eqref{eq:section6-fixed-grid-cauchy}, and scalar dominated
convergence on \([1,2]\times\{0,1\}^{\mathbb Z}\) show that
\(\{T_{m,n}\phi\}_{m,n}\) is a Cauchy family in \(X\).  Hence it converges
in \(X\).

\medskip

It remains to identify the limit. As in the proof of Theorem~\ref{UWB}, the  functions  $\Xi $ and $\widetilde \psi$ are compactly supported, belong to $C^1(\R)$, and have zero
mean. Hence the pair $(\Xi,\widetilde \psi)$ satisfies the admissibility
condition \eqref{eq admisibilidad}.
Therefore, by Corollary~\ref{general average}, applied
with \(f=\Xi\) and \(g=\psi\), or equivalently by
\eqref{eq:averaged-truncated-sha-continuous-scale} and
Theorem~\ref{continuous wavelet hilbert},
\[
T_{m,n}\phi
\longrightarrow
(A_\Xi I_{\mathrm d}+B_\Xi H)\phi
\]
in the sense of tempered distributions.  Since the same family converges in
the norm of \(X\), the two limits agree.  Thus
\eqref{eq:norm-convergence-main} holds for every
\(\phi\in C_c^\infty(\mathbb R)\).

\bigskip

Finally, Theorem~\ref{teo:sha-bounded-generic-window}, its weighted analogue,
and Minkowski's inequality give
\[
\sup_{m,n}\|T_{m,n}\|_{X\to X}<\infty.
\]
The operator \(A_\Xi I_{\mathrm d}+B_\Xi H\) is bounded on \(X\).  Given
\(f\in X\), choose \(\phi\in  C_c^\infty(\mathbb R)\) with
\(\|f-\phi\|_X\) arbitrarily small.  Then
\[
\begin{aligned}
\|T_{m,n}f-(A_\Xi I_{\mathrm d}+B_\Xi H)f\|_X
&\le
\|T_{m,n}(f-\phi)\|_X \\
&\quad+
\|T_{m,n}\phi-(A_\Xi I_{\mathrm d}+B_\Xi H)\phi\|_X \\
&\quad+
\|(A_\Xi I_{\mathrm d}+B_\Xi H)(\phi-f)\|_X.
\end{aligned}
\]
The first and third terms are uniformly controlled by \(\|f-\phi\|_X\),
whereas the middle term tends to zero.  This proves the theorem.
\end{proof}

\medskip

\section*{Declaration of generative AI in the manuscript preparation process}

A large language model was used to improve the English exposition and to check notational consistency. The models available in June of this year also contributed to mathematical discussions that helped resolve a gap previously identified by the authors in the proof of Theorem~\ref{thm:notinV1}, concerning the non-degeneracy of the Hilbert-transform component. The authors developed, simplified, and independently verified the final proof. They take full responsibility for the content of the manuscript.

\end{document}